\documentclass[hidelinks]{siamart251216}
\usepackage{amssymb}
\usepackage{needspace}
\usepackage{placeins}
\usepackage{float}
\usepackage{yhmath}

\newcommand{\beq}{\begin{equation}}
\newcommand{\eeq}{\end{equation}}

\newsiamthm{theo}{Theorem}
\newsiamthm{lem}{Lemma}
\newsiamthm{Prop}{Proposition}
\newsiamthm{cor}{Corollary}
\newsiamthm{defn}{Definition}

\newsiamremark{rem}{Remark}
\newsiamremark{ex}{Example}

\numberwithin{equation}{section}

\author{
A. Bourget\thanks{ Department of Mathematics, California State University, Fullerton, Fullerton, CA 92834, USA
(\email{abourget@fullerton.edu},
\email{tmcmillen@fullerton.edu}).
}
\and T. McMillen\footnotemark[1]
}

\title{Lyapunov Stability of Fornasini--Marchesini Systems: Wiener-Algebra Methods and a Complete  \(2\times2\) Classification}

\headers{Stability of Fornasini--Marchesini Systems}{A. Bourget and T. McMillen}
\date{}

\begin{document}

\maketitle

\begin{abstract}
We study Lyapunov stability of two-dimensional Fornasini–Marchesini systems
\[
x_{i,j}=Ax_{i-1,j}+Bx_{i,j-1},
\]
where \(A,B\in \mathcal M_n(\mathbb C)\), under arbitrary bounded boundary data. For matrices of any size, we establish a necessary and sufficient condition for Lyapunov stability in terms of uniform Wiener-norm bounds on powers of two associated transfer matrices. We then relate these bounds to the contact order and phase variation of critical eigenvalue branches. For \(2\times2\) coefficient matrices, we obtain a complete classification of asymptotic stability, neutral stability, and instability, together with an explicit algebraic criterion involving the characteristic polynomial \(\det(I-zA-wB)\).  The classification identifies nonlinear phase variation and resonant coupling as distinct mechanisms of instability on the critical spectral boundary. In particular, we exhibit a family of unstable systems for which \(zA+wB\) is unitary for every \(|z|=|w|=1\).
\end{abstract}

\begin{keywords}
Fornasini--Marchesini systems, Lyapunov stability, multidimensional discrete systems, Wiener algebra, matrix pencils, spectral theory
\end{keywords}

\begin{AMS}
93D05, 93C35, 15A18, 42A20
\end{AMS}


\section{Introduction}

We consider two-dimensional Fornasini--Marchesini (FM) systems of the form
\begin{equation}\label{FM}
x_{i,j}=Ax_{i-1,j}+Bx_{i,j-1}, \qquad i,j\geq 1,
\end{equation}
where $A,B\in {\mathcal M}_n(\mathbb C)$. Given bounded boundary sequences $\{x_{i,0}\}_{i\geq 1}$ and $\{x_{0,j}\}_{j\geq 1}$, we denote the resulting system by ${\cal S}(A,B)$.

Fornasini--Marchesini systems originated in the pioneering work of Fornasini and Marchesini \cite{FM78,FM80}, who developed state-space models for multidimensional dynamical systems. Such systems arise in applications including digital filtering, image processing, and multidimensional control; see the survey of Ga{\l}kowski and Rogers \cite{GaRo18} for an overview of the development of the theory and its applications. Their stability has been studied using a variety of approaches, including spectral, polynomial, and matrix-inequality methods \cite{BaCl23,Chesi2024}. In the present work, we consider Lyapunov stability under arbitrary bounded boundary data, without imposing convergence or decay conditions on those data.

Let $\rho$ denote the spectral radius, $\|\cdot\|_2$ the matrix norm induced by the Euclidean norm, and $\mathbb T=\{z\in\mathbb C:|z|=1\}$ the unit circle. A fundamental quantity associated with $\mathcal S(A,B)$ is the \emph{maximal toral spectral radius}, defined by
\begin{equation}\label{toral}
	\rho_{\mathbb T}(A,B) =\max_{(z,w)\in\mathbb T^2}\rho(zA+wB).
\end{equation}
Informally, Lyapunov stability means that bounded boundary data produce bounded solutions. Attractivity means that solutions converge to zero as both indices tend to infinity. A system is asymptotically stable if it is both Lyapunov stable and attractive, and neutrally stable if it is Lyapunov stable but not attractive. Precise definitions are given in Section 2.

In \cite{BoMc26S}, we established the following spectral criteria.

\Needspace{8\baselineskip}
\begin{theo}\label{thm:spectral-criterion}
Let $A,B\in {\cal M}_n(\mathbb C)$. Then:
\par\vspace{4pt}
\begin{itemize}
\setlength{\itemsep}{4pt}
\item[(a)] If $\rho_{\mathbb T}(A,B)<1$, then ${\cal S}(A,B)$ is asymptotically stable.

\item[(b)] If $\rho_{\mathbb T}(A,B)>1$, then ${\cal S}(A,B)$ is unstable.

\item[(c)] If $\rho_{\mathbb T}(A,B)=1$ and $zA+wB$ has a defective unimodular eigenvalue for some $(z,w)\in\mathbb T^2$, then ${\cal S}(A,B)$ is unstable.
\end{itemize}
\end{theo}

Thus, the principal unresolved case is characterized by the following two spectral conditions:
\begin{equation*}
\begin{aligned}
\text{(SC1)}\qquad & \rho_{\mathbb T}(A,B)=1,\\[4pt]
\text{(SC2)}\qquad & \text{Every unimodular eigenvalue of } zA+wB \text{ is semisimple,}\\
& \text{for every }(z,w)\in\mathbb T^2.
\end{aligned}
\end{equation*}
In \cite{BoMc26S}, we exhibited systems satisfying both (SC1) and (SC2) that are neutrally stable, as well as systems that are unstable. Thus, even after defective unimodular eigenvalues have been excluded, the spectral properties of the pencil $zA+wB$ do not determine Lyapunov stability. 

In fact, Proposition~\ref{prop:orthogonal-splitting} shows that even the stronger condition
\[ \sup_{(z,w) \in \mathbb T^2}\sup_{n\ge0} \|(zA+wB)^n\|_2=1 \]
is insufficient for Lyapunov stability. The proposition exhibits an entire family of systems for which $zA+wB$ is unitary at every point of the torus, yet the corresponding FM systems are unstable except in a few exceptional cases. This demonstrates that Lyapunov stability depends on more than the
spectral and power-boundedness properties of the individual matrices in the pencil.

The purpose of the present paper is to investigate this critical regime. Our starting point is a necessary and sufficient condition for Lyapunov stability, valid for matrices of arbitrary size, in terms of uniform Wiener-norm bounds on powers of two associated matrix-valued transfer functions. These norms measure the absolute summability of the coefficients governing the propagation of boundary data into the interior of the lattice. We then develop estimates that relate the growth of Wiener norms to the contact order and phase variation of critical eigenvalue branches.

Using these methods, we obtain a complete stability classification for $2\times2$ coefficient matrices. In particular, we characterize neutral stability
both for simultaneously triangularizable pairs and for pairs with no common eigenvector. The latter case reveals two distinct mechanisms: isolated critical eigenvalues whose phase behavior determines stability, and an exceptional nilpotent case with infinitely many critical points. We also derive an explicit algebraic criterion involving the characteristic polynomial $\det(I-zA-wB)$. The resulting criteria provide a way to distinguish systems whose solutions remain uniformly bounded under arbitrary bounded boundary inputs from systems that satisfy the usual spectral conditions but nevertheless exhibit unbounded amplification.

The paper is organized as follows. Section 2 recalls the stability definitions and preliminary results. Section 3 establishes the Wiener-algebra characterization of Lyapunov stability. Section 4 develops estimates for isolated critical eigenvalues and unimodular arcs.  Section 5 treats simultaneously triangularizable pairs, and Section 6 establishes the complete $2\times 2$ classification, including an explicit algebraic criterion for Lyapunov stability. We then present several examples on the critical spectral boundary, illustrating both neutral stability and instability and showing how the classification criteria apply in practice. Section 7 discusses the obstacles to extending the classification to higher dimensions.

\section{Definitions and preliminary results}
\label{sec:preliminaries}

We recall the stability notions used throughout the paper. For bounded boundary data
\[ \xi=\bigl(\{x_{i,0}\}_{i\ge1},\{x_{0,j}\}_{j\ge1}\bigr), \]
define
\[ \|\xi\|_\infty = \max\left\{ \sup_{i\ge1}\|x_{i,0}\|, \sup_{j\ge1}\|x_{0,j}\| \right\}. \]

\begin{defn}
The system $\mathcal S(A,B)$ is said to be
\begin{enumerate}
\item[(a)] \emph{Lyapunov stable} if, for every $\varepsilon>0$, there exists $\delta>0$ such that $\|\xi\|_\infty<\delta$ implies
\[ \|x_{i,j}\|<\varepsilon \qquad\text{for all }i,j\ge1. \]

\item[(b)] \emph{Attractive} if there exists $\delta>0$ such that, for every boundary data $\xi$ satisfying $\|\xi\|_\infty<\delta$, the corresponding solution satisfies
\[ x_{i,j}\longrightarrow 0 \qquad\text{as }i,j\to\infty \]
in the sense of Pringsheim convergence; that is, for every $\varepsilon>0$, there exists $N$ such that $\|x_{i,j}\|<\varepsilon$ whenever $i,j\ge N$.

\item[(c)] \emph{Asymptotically stable} if it is both Lyapunov stable and attractive.

\item[(d)] \emph{Neutrally stable} if it is Lyapunov stable but not attractive.

\item[(e)] \emph{Unstable} if it is not Lyapunov stable.
\end{enumerate}
\end{defn}

As shown in~\cite{BoMc26S}, attractivity implies Lyapunov stability for FM systems with arbitrary bounded boundary data, where convergence is
understood in the sense of Pringsheim. Thus, in the present setting, asymptotic stability is equivalent to attractivity.

\begin{rem} \label{invariance}
The stability properties defined above are invariant under simultaneous similarity transformations and independent unimodular scalings of $A$ and $B$. More precisely, let $P\in GL_n(\mathbb C)$ and $\zeta,\omega\in\mathbb T$. Then $\mathcal S(A,B)$ and
\[ S\bigl(\zeta P^{-1}AP,\, \omega P^{-1}BP\bigr) \]
have the same stability classification.

Indeed, if $\{x_{i,j}\}$ is a solution of $\mathcal S(A,B)$, then
\[ y_{i,j}=\zeta^i\omega^j P^{-1}x_{i,j} \]
satisfies
\[ y_{i,j} =\zeta P^{-1}AP\,y_{i-1,j} +\omega P^{-1}BP\,y_{i,j-1}.\]
Since $|\zeta|=|\omega|=1$ and $P$ is invertible, this transformation preserves boundedness and convergence to zero in the sense of Pringsheim.
The same holds for its inverse. Consequently, Lyapunov stability, attractivity, asymptotic stability, neutral stability, and instability are all invariant under these transformations.
\end{rem}

We will also use the following representation formula (see~\cite{BoMc26S}).
\begin{Prop} 
\label{BigForm}
	For every $i,j \in \mathbb{N}$, the solution of \eqref{FM} satisfies
	\begin{equation} \label{BigFormEqn}
		x_{i,j} = \sum_{k=0}^{j-1} W_{i-1,k}(A,B)\, A x_{0,j-k} + \sum_{k=0}^{i-1} W_{k,j-1}(A,B)\, B x_{i-k,0},
	\end{equation}
	where $W_{i,j}(A,B)$ denotes the sum of all words in the letters $A$ and $B$ containing exactly $i$ copies of $A$ and $j$ copies of $B$. 
\end{Prop}

\begin{rem}\label{rem:scalar-stability}
For the scalar FM system $\mathcal S(a,b)$, with $a,b\in\mathbb C$, the stability classification is
\[ \begin{aligned}
      |a|+|b|<1 & \quad\Longleftrightarrow\quad \text{asymptotic stability},\\
     |a|+|b|=1 & \quad\Longleftrightarrow\quad \text{neutral stability},\\
     |a|+|b|>1 & \quad\Longleftrightarrow\quad \text{instability}.
\end{aligned}\]
Indeed, $\rho_{\mathbb T}(a,b)=|a|+|b|$. The strict inequalities follow from Theorem~\ref{thm:spectral-criterion}, while in the critical case Lyapunov stability follows by induction and attractivity fails because nondecaying solutions exist.
\end{rem}

\section{Wiener norm criterion}
\label{sec:wiener-norm}

The Wiener algebra provides a natural framework for studying the absolute summability of the coefficients of analytic generating functions; see, for example, \cite{Ka04}. In the present setting, the coefficients of certain matrix-valued transfer functions describe the propagation of boundary data into the interior of the lattice. 

For $A,B\in {\mathcal M}_n(\mathbb C)$, define the associated transfer matrices
\begin{equation}\label{eq:transfer-matrices}
T(w)=(I-wB)^{-1}A,\qquad U(z)=(I-zA)^{-1}B,
\end{equation}
initially as formal power series about the origin.

For a matrix-valued power series
\[ F(z)=\sum_{k=0}^{\infty}F_kz^k, \]
its \emph{analytic Wiener norm} is defined by
\[ \|F\|_{\mathcal W} =\sum_{k=0}^{\infty}\|F_k\|, \]
where $\|\cdot\|$ is any fixed matrix norm. We now characterize Lyapunov stability in terms of the uniform Wiener-norm boundedness of the powers of the transfer matrices.

\begin{theo}[Wiener criterion for Lyapunov stability] \label{WienerNormTheorem}
Let $A,B\in\mathcal M_n(\mathbb C)$, and let $T$ and $U$ be the associated transfer matrices. Then $\mathcal S(A,B)$ is Lyapunov stable if and only if
\begin{equation}\label{eq:wiener-stability}
	\sup_{m\ge1} \|T^m\|_{\mathcal W} < \infty,  \qquad \text{and} \qquad \sup_{m\geq 1}	\|U^m\|_{\mathcal W}<\infty.
\end{equation}
\end{theo}

\medskip

\begin{proof}
Recall that the noncommutative word sums $W_{p,q}(A,B)$ are defined by
\[ (I-zA-wB)^{-1} =\sum_{p,q\geq 0}W_{p,q}(A,B)z^pw^q,\]
where the identity is understood in the ring of formal power series.

We first express the coefficients of the boundary transfer functions in terms of powers of $T$ and $U$. Since
\[ I-zA-wB =(I-wB)(I-zT(w)), \]
we obtain
\begin{align*}
(I-zA-wB)^{-1}A &=(I-zT(w))^{-1}T(w) =\sum_{p=0}^{\infty}z^p T(w)^{p+1}.
\end{align*}
On the other hand,
\[ (I-zA-wB)^{-1}A =\sum_{p,q\geq 0}W_{p,q}(A,B)A\,z^pw^q. \]
Comparing coefficients of $z^p$ gives
\begin{equation}\label{eq:transfer-C-coeff}
{T(w)^{p+1} =\sum_{q=0}^{\infty}W_{p,q}(A,B)A\,w^q.}
\end{equation}

Similarly, the factorization
\[ I-zA-wB=(I-zA)(I-wU(z)) \]
yields
\begin{align*}
(I-zA-wB)^{-1}B &=(I-wU(z))^{-1}U(z) =\sum_{q=0}^{\infty}w^q U(z)^{q+1}.
\end{align*}
Consequently,
\begin{equation}\label{eq:transfer-E-coeff}
{U(z)^{q+1} =\sum_{p=0}^{\infty}W_{p,q}(A,B)B\,z^p.}
\end{equation}

By the definition of the Wiener norm, \eqref{eq:transfer-C-coeff} and \eqref{eq:transfer-E-coeff} imply
\begin{equation}\label{eq:transfer-C-wiener}
\|T(w)^m\|_{\mathcal W} =\sum_{q=0}^{\infty}\|W_{m-1,q}(A,B)A\|.
\end{equation}
and
\begin{equation}\label{eq:transfer-E-wiener}
\|U(z)^m\|_{\mathcal W} =\sum_{p=0}^{\infty}\|W_{p,m-1}(A,B)B\|.
\end{equation}

We first prove that uniform boundedness of the Wiener norms implies Lyapunov stability. Suppose that 
\[ M_T:=\sup_{m\geq 1} \|T(w)^m\|_{\mathcal W}<\infty \]
and
\[ M_U:=\sup_{m\geq 1} \|U(z)^m\|_{\mathcal W}<\infty. \]

Let the boundary data $\xi$ satisfy $\|\xi\|_\infty\leq\delta$. By Proposition~\ref{BigForm}, the corresponding solution satisfies
\[ x_{i,j} =\sum_{k=0}^{j-1}W_{i-1,k}(A,B)A\,x_{0,j-k} +\sum_{k=0}^{i-1}W_{k,j-1}(A,B)B\,x_{i-k,0}. \]
Taking norms and using \eqref{eq:transfer-C-wiener}--\eqref{eq:transfer-E-wiener}, we obtain
\begin{align*}
\|x_{i,j}\| &\leq \delta\sum_{k=0}^{j-1} \|W_{i-1,k}(A,B)A\| + \delta\sum_{k=0}^{i-1} \|W_{k,j-1}(A,B)B\|\\
&\leq \delta\|T(w)^i\|_{\mathcal W} +\delta\|U(z)^j\|_{\mathcal W}\\
&\leq(M_T+M_U)\delta.
\end{align*}
Thus the interior solution is uniformly bounded by a constant times the boundary norm. Together with the boundary estimates, this proves Lyapunov stability.

Conversely, suppose that $\mathcal S(A,B)$ is Lyapunov stable. Since the recurrence is linear, Lyapunov stability implies that there exists $M>0$ such that
\begin{equation}\label{eq:lyapunov-uniform-bound}
\sup_{i,j\geq 1}\|x_{i,j}\| \leq M \| \xi \|_\infty
\end{equation}
for every bounded boundary data $\xi$.

Since all norms on $\mathbb C^n$ are equivalent, we may use the vector maximum norm and its induced matrix norm throughout the remainder of the proof. Set the boundary data on the horizontal axis equal to zero. Then
\[ x_{i,j} = \sum_{k=0}^{j-1}W_{i-1,k}(A,B)A\,x_{0,j-k}. \]
Fix $i,j\geq 1$, and write
\[ D_k=W_{i-1,k}(A,B)A,\qquad 0\leq k\leq j-1. \]

Fix a row index $r\in\{1,\ldots,n\}$. Since the vectors $x_{0,j-k}$ may be chosen independently, we may choose each of their components to have
modulus at most one and phases such that
\[ \left[ \sum_{k=0}^{j-1}D_kx_{0,j-k} \right]_r = \sum_{k=0}^{j-1}\sum_{s=1}^n|(D_k)_{rs}|. \]
The uniform bound \eqref{eq:lyapunov-uniform-bound} therefore gives
\[ \sum_{k=0}^{j-1}\sum_{s=1}^n|(D_k)_{rs}| \leq M. \]
This holds for every $r$. Hence
\begin{align*}
\sum_{k=0}^{j-1}\|D_k\|_\infty &=\sum_{k=0}^{j-1} \max_r\sum_{s=1}^n|(D_k)_{rs}|\\
&\leq \sum_{r=1}^n\sum_{k=0}^{j-1} \sum_{s=1}^n|(D_k)_{rs}|\\
&\leq nM.
\end{align*}

Letting $j\to\infty$, we obtain
\[ \sum_{k=0}^{\infty} \|W_{i-1,k}(A,B)A\|_\infty \leq nM. \]
Since this estimate is independent of $i$, \eqref{eq:transfer-C-wiener} gives
\[ \sup_{i\geq 1}\|T(w)^i\|_{\mathcal W}<\infty. \]

Finally, set the boundary data on the vertical axis equal to zero and repeat the same argument with
\[ x_{i,j} =\sum_{k=0}^{i-1}W_{k,j-1}(A,B)B\,x_{i-k,0}. \]
We obtain
\[ \sum_{k=0}^{\infty} \|W_{k,j-1}(A,B)B\|_\infty \leq nM \]
for every $j\geq 1$. By \eqref{eq:transfer-E-wiener}, this implies
\[ \sup_{j\geq 1}\|U(z)^j\|_{\mathcal W}<\infty. \]
Both Wiener-norm conditions are therefore necessary. This completes the proof.
\end{proof}

\section{Wiener algebra estimates at critical spectral points} \label{sec:wiener-critical}

In this section we develop Wiener-algebra estimates needed to analyze the critical spectral boundary. The behavior of powers of unimodular functions in the Wiener algebra is closely related to the classical Beurling--Helson theorem \cite{BeHe53} and its quantitative refinements \cite{Le10}. Related matrix-valued questions were studied by Brenner \cite{Br68}. Our setting involves an additional effect: near an isolated critical point, increasing powers exhibit both localization, due to the decay of the eigenvalue modulus, and oscillation, due to variation of its phase. We show that the balance between these effects is governed by the order of contact and the phase variation of the critical eigenvalue.

We extend the analytic Wiener norm introduced in Section 3 to functions on the unit circle. For a smooth matrix-valued function $F$ on $\mathbb T$, define
\[ \widehat F(k) =\frac{1}{2\pi}\int_{-\pi}^{\pi} F(e^{it})e^{-ikt}\,dt, \qquad \|F\|_{\mathcal W(\mathbb T)} =\sum_{k\in\mathbb Z}\|\widehat F(k)\|. \]
When $F$ is holomorphic on a neighborhood of the closed unit disk, this agrees with the analytic Wiener norm defined in Section 3. We use the Frobenius norm in intermediate $L^2$ estimates.

\subsection{Isolated critical points}

We begin with a scalar estimate that will serve as the basis for our analysis of isolated critical eigenvalues.

\begin{lem}[Phase and contact order] \label{lem:phase-contact}
Let $h$ be holomorphic and nonvanishing in a neighborhood of $\zeta\in\mathbb T$. Suppose that, for some $\varepsilon>0$,
\[ |h(\zeta)|=1, \qquad |h(\zeta e^{it})|<1 \quad (0<|t|<\varepsilon). \]
Then, there exist real-analytic functions $\varphi$ and $\theta$ near $t=0$ such that
\[ h(\zeta e^{it})=\exp\{-\varphi(t)+i\theta(t)\}. \]
Moreover, for some integer $m\geq1$ and $a>0$,
\begin{equation}\label{eq:contact}
	\varphi(t)=at^{2m}+O(t^{2m+1}).
\end{equation}
Write the Taylor expansion of the phase as
\begin{equation}\label{eq:phase}
	\theta(t)=\theta_0+\nu t+\sum_{j\geq2}b_jt^j.
\end{equation}
	
Let $\chi\in C_c^\infty((-\varepsilon,\varepsilon))$ be equal to one near zero, let $p$ be smooth, and set
\[ g_r(t)=\chi(t)p(t)h(\zeta e^{it})^r, \qquad r\geq1, \]
viewed as a smooth function on $\mathbb T$ by extension by zero. Then the following assertions hold.
\begin{enumerate}
	\item[(a)] If $b_2=\cdots=b_{2m-1}=0$, with the condition understood as vacuous when $m=1$, then
	\begin{equation}
		sup_{r\ge1}\|g_r\|_{\mathcal W(\mathbb T)}<\infty.
	\end{equation}	
	
	\item[(b)] Suppose $p(0)\neq0$, and let $k$ be the smallest integer satisfying $2\leq k<2m$ and $b_k\neq0$. Then there exists $c>0$ such that
		\begin{equation}\label{eq:contact-lower-bound}
			\|g_r\|_{\mathcal W(\mathbb T)} \geq c\,r^{1/k-1/(2m)}, \qquad r\geq1.
		\end{equation}
		In particular, these Wiener norms are unbounded.
\end{enumerate}
\end{lem}

\medskip

\begin{figure}[H]
	\centering
	\includegraphics[width=0.75\textwidth]{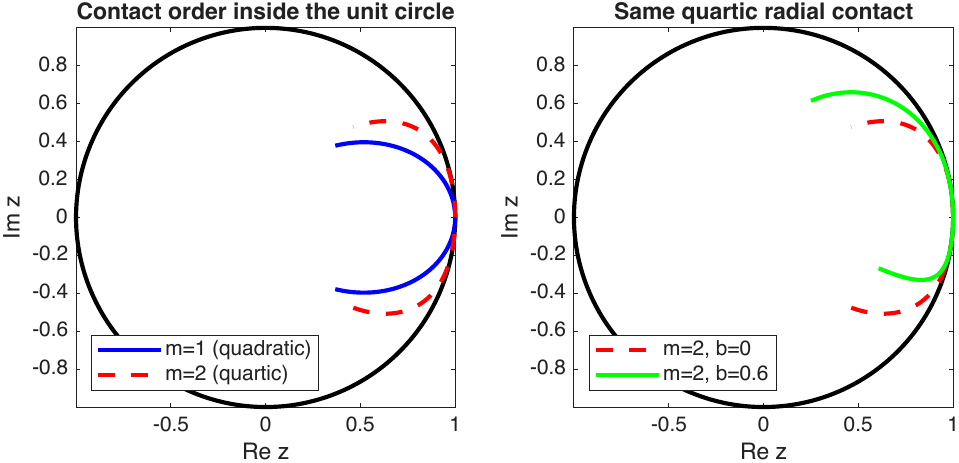}
	\caption{Contact order and phase variation near $\zeta=1$. The local curves are parametrized by $h_{m,b}(e^{it})=\exp\{-t^{2m}+i(t+bt^2)\}$. (Left) Quadratic and quartic contact with affine phase ($b=0$). (Right) Two curves with the same quartic modulus but different phases ($b=0$ and $b=0.6$).}
	\label{fig:contact-phase-geometry}
\end{figure}

Figure~\ref{fig:contact-phase-geometry} illustrates the two competing effects underlying Lemma~\ref{lem:phase-contact}. The contact order determines how rapidly the modulus of \(h\) decreases away from the unit circle, while the phase determines how the Fourier coefficients of its powers are distributed. The left panel compares quadratic and quartic contact: the quartic curve remains closer to the unit circle near the critical point. The right panel shows two curves with identical quartic contact but different phase behavior. Although their moduli agree, their Wiener norms behave very differently.

To understand this distinction, consider the powers \(h^r\) as \(r\) becomes large. Since \(|h(\zeta e^{it})|^r=e^{-r\varphi(t)}\) and \(\varphi(t)\sim at^{2m}\), these powers become concentrated in a neighborhood of width \(r^{-1/(2m)}\) around \(t=0\). The linear part of the phase, \(r\nu t\), merely shifts the center of the Fourier spectrum. If $b_2= \cdots =b_{2m-1}=0$, the remaining phase variation is \(rO(t^{2m})\), which stays bounded on this shrinking neighborhood. The Fourier coefficients therefore remain concentrated on the natural frequency scale \(r^{1/(2m)}\), and their absolute sum remains uniformly bounded.

The situation changes when the phase contains a lower-order nonlinear term \(b_k t^k\), with \(k<2m\). On the same shrinking neighborhood, this produces oscillations of size \(r^{1-k/(2m)}\), which grow without bound. The resulting Fourier spreading is quantified in the proof by combining a van der Corput estimate with Parseval's identity, yielding the lower bound \(r^{1/k-1/(2m)}\) for the Wiener norm. In particular, the quartic-contact example with a quadratic phase term exhibits growth of order at least \(r^{1/4}\), whereas the corresponding phase-flat example has uniformly bounded Wiener norms.

\begin{proof}[Proof of Lemma~\ref{lem:phase-contact}]
The nonvanishing of $h$ near $\zeta$ guarantees the existence of a local holomorphic logarithm. Consequently, $\varphi(t)=-\log|h(\zeta e^{it})|$ and a continuous choice of $\theta(t)=\arg h(\zeta e^{it})$ are real analytic near $t=0$.

The function $\varphi$ is nonnegative and has an isolated zero at $t=0$. Its first nonzero Taylor coefficient must therefore be positive and of even order, proving \eqref{eq:contact}. Equation \eqref{eq:phase} is simply the Taylor expansion of $\theta$.

Moreover, the expansion \eqref{eq:contact} and the real analyticity of $\varphi$ imply that there exist constants $c_0,C_0>0$ such that, for all sufficiently small $|t|$,
\begin{equation}\label{eq:phi-bounds}
	c_0|t|^{2m}\leq\varphi(t)\leq C_0|t|^{2m}, \qquad |\varphi'(t)|\leq C_0|t|^{2m-1}.
\end{equation}
Using the lower bound in \eqref{eq:phi-bounds} and the boundedness of $\chi p$, we obtain
\[ \|g_r\|_{L^2}^2 \leq C\int_{\mathbb R}e^{-2c_0r|t|^{2m}}\,dt \leq Cr^{-1/(2m)}. \]
Thus, setting $\sigma_r=r^{1/(2m)}$, we have
\begin{equation} \label{eq:localized-L2}
	\|g_r\|_{L^2}=O(\sigma_r^{-1/2}).
\end{equation}
Differentiating after removing the linear oscillation gives
\[ \left(\frac{d}{dt}-ir\nu\right)g_r(t) =h(\zeta e^{it})^r \left\{(\chi p)'(t) +r\chi(t)p(t)\big[-\varphi'(t) +i(\theta'(t)-\nu)\big]\right\}. \]
Thus, for a constant independent of $r$,
\[  \left|\left(\frac{d}{dt}-ir\nu\right)g_r(t)\right| \leq C(1+r|t|^{2m-1})e^{-c_0r|t|^{2m}}, \]
and rescaling $t=\sigma_r^{-1}u$ yields
\begin{equation}\label{eq:localized-derivative}
 \left\|\left(\frac{d}{dt}-ir\nu\right)g_r\right\|_{L^2} =O(\sigma_r^{1/2}).
\end{equation}
A standard comparison with an integral gives
\begin{equation}\label{eq:shifted-weight}
	\sum_{\ell\in\mathbb Z} \frac{1}{1+(\ell-r\nu)^2/\sigma_r^2} \leq C\sigma_r, \qquad r\geq1,
\end{equation}
where $C$ is independent of $r$. 

Observe that
\[ \widehat{g_r'}(\ell)-ir\nu\,\widehat{g_r}(\ell) =i(\ell-r\nu)\widehat{g_r}(\ell). \]
Thus, Parseval's identity gives
\begin{equation} \label{eq:fourier-derivative-L2}
\sum_{\ell\in\mathbb Z} (\ell-r\nu)^2|\widehat{g_r}(\ell)|^2 = \left\| \left(\frac{d}{dt}-ir\nu\right)g_r \right\|_{L^2}^2. 
\end{equation}

Applying weighted Cauchy--Schwarz, then Parseval and \eqref{eq:localized-L2}--\eqref{eq:fourier-derivative-L2}, gives
\begin{align*}
 \sum_{\ell\in\mathbb Z}|\widehat g_r(\ell)| &\leq \left(\sum_{\ell\in\mathbb Z} \frac{1}{1+(\ell-r\nu)^2/\sigma_r^2}\right)^{1/2}
 \left(\sum_{\ell\in\mathbb Z} \left[1+\frac{(\ell-r\nu)^2}{\sigma_r^2}\right] |\widehat g_r(\ell)|^2\right)^{1/2}\\
 &\leq C\sigma_r^{1/2} \left(\|g_r\|_{L^2}^2 +\sigma_r^{-2}
      \left\|\left(\frac{d}{dt}-ir\nu\right)g_r \right\|_{L^2}^2\right)^{1/2}  \leq C.
\end{align*}
This proves the first assertion.

To prove (b), suppose $b_k\neq0$ is the first nonlinear phase coefficient with $k<2m$.  On a sufficiently short interval containing zero, $|\theta^{(k)}(t)|\geq c_1>0$.  Write
\[ g_r(t)=a_r(t)e^{ir\theta(t)},\qquad a_r(t)=\chi(t)p(t)e^{-r\varphi(t)}. \]
The amplitudes satisfy the uniform bounded-variation estimate
\begin{equation}\label{eq:amplitude-BV}
 \|a_r\|_{L^\infty}+\|a_r'\|_{L^1}\leq C.
\end{equation}
Indeed, $\varphi'(t)$ has the sign of $t$ sufficiently near zero, and therefore
\[ r\int |\varphi'(t)|e^{-r\varphi(t)}\,dt\leq2; \]
the remaining terms in $a_r'$ are uniformly integrable.

Since $\theta^{(k)}(0)=k!b_k\ne0$, we may choose the support of $\chi$ sufficiently small that $|\theta^{(k)}(t)|\geq c_1>0$ throughout its support. For each $\ell\in\mathbb Z$, the phase $\psi_{r,\ell}(t)=r\theta(t)-\ell t$ satisfies
\[ |\psi_{r,\ell}^{(k)}(t)| =r|\theta^{(k)}(t)|\geq c_1r, \]
uniformly in $\ell$, since $k\geq2$. The $k$-th derivative van der Corput (see, e.g., \cite{St93}) estimate, together with \eqref{eq:amplitude-BV}, therefore gives
\[ |\widehat g_r(\ell)| \leq Cr^{-1/k} \left(\|a_r\|_{L^\infty} +\|a_r'\|_{L^1}\right)\leq Cr^{-1/k}. \]
Consequently,
\begin{equation}\label{eq:vdC-coeff}
	\sup_{\ell\in\mathbb Z} |\widehat g_r(\ell)|\leq Cr^{-1/k}.
\end{equation}

Since $p(0)\neq0$ and $\chi=1$ near zero, the upper bound in \eqref{eq:phi-bounds} and integration over $|t|\leq c\sigma_r^{-1}$ show that
\begin{equation}\label{eq:lower-L2}
 \|g_r\|_{L^2}^2\geq c\sigma_r^{-1}=cr^{-1/(2m)}.
\end{equation}
Finally, Parseval and \eqref{eq:vdC-coeff} imply
\[ \|g_r\|_{\mathcal W(\mathbb T)} \geq\frac{\displaystyle \sum_{\ell\in\mathbb Z}|\widehat g_r(\ell)|^2} {\displaystyle
    \sup_{\ell\in\mathbb Z}|\widehat g_r(\ell)|} \geq cr^{1/k-1/(2m)}, \]
as claimed.
\end{proof}

\begin{figure}[H]
	\centering
	\includegraphics[width=0.85\textwidth]{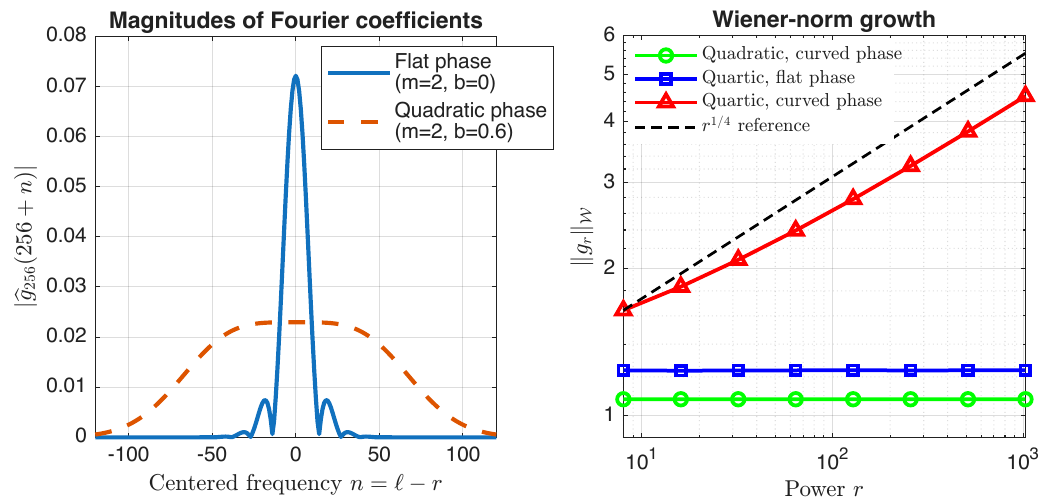}
	\caption{Fourier behavior of powers of the local models in Figure~\ref{fig:contact-phase-geometry}. (Left) Magnitudes of Fourier coefficients for
	$r=256$, centered at $\ell=r$, comparing quartic contact with affine ($b=0$) and nonlinear ($b=0.6$) phase. (Right) Numerically computed Wiener norms for a quadratic-contact model ($m=1$, $b=0.6$) and two quartic-contact models ($m=2$, $b=0$ and $b=0.6$). The dashed reference
	curve is proportional to $r^{1/4}$.}
	\label{fig:contact-phase-fourier}
\end{figure}

Figure~\ref{fig:contact-phase-fourier} provides a numerical illustration of these estimates. The phase-flat quartic example has Fourier coefficients concentrated near the central frequency, whereas the quadratic phase term produces a substantially broader spectrum. The corresponding Wiener norms remain bounded in the first case and grow in the second, consistently with the lower bound in Lemma~\ref{lem:phase-contact}.

We now extend Lemma~\ref{lem:phase-contact} to matrix-valued functions with finitely many critical points and algebraically simple peripheral eigenvalues.

\begin{theo}[Finite critical sets] \label{thm:finite-critical}
Let $M$ be an $n\times n$ matrix-valued function, holomorphic on a neighborhood of $\mathbb T$, with
\[ \rho(M(w))\leq1\qquad(w\in\mathbb T). \]
Suppose that the set
\[ E=\{w\in\mathbb T:\rho(M(w))=1\} \]
is finite, and that every eigenvalue of $M(\zeta)$ on $\mathbb T$ is algebraically simple for each $\zeta \in E$. For each $\zeta\in E$ and each unimodular eigenvalue of $M(\zeta)$, let $\lambda(w)$ denote its local analytic continuation, which we call a \emph{peripheral branch at $\zeta$}.
Along the unit circle, its modulus and phase have expansions
\begin{equation}\label{eq:matrix-contact}
 \begin{aligned}
 -\log|\lambda(\zeta e^{it})| &=a t^{2m}+O(t^{2m+1}),& a&>0,\\
 \arg\lambda(\zeta e^{it}) &=\theta_0+\nu t +\sum_{j=2}^{2m-1}b_jt^j+O(t^{2m}).
 \end{aligned}
\end{equation}
Then
\begin{equation}\label{eq:matrix-wiener-criterion}
 \sup_{r\geq0}\|M^r\|_{\mathcal W(\mathbb T)}<\infty
\end{equation}
if and only if $b_2=\cdots=b_{2m-1}=0$ for every peripheral branch at every $\zeta\in E$. If one of these branches has first nonzero coefficient $b_k$ with $2\leq k<2m$, then
\begin{equation}\label{eq:matrix-growth}
 \|M^r\|_{\mathcal W(\mathbb T)} \geq c r^{1/k-1/(2m)}\qquad(r\geq1).
\end{equation}
\end{theo}

\medskip

\begin{proof}
Fix $\zeta\in E$. Since the peripheral eigenvalues of $M(\zeta)$ are algebraically simple, analytic perturbation theory provides holomorphic eigenvalue
branches $\lambda_j(w)$ and corresponding rank-one Riesz projections $P_j(w)$ near $\zeta$. On a sufficiently small arc about $\zeta$,
\begin{equation}\label{eq:spectral-decomposition}
	M(w)^r=\sum_j\lambda_j(w)^rP_j(w)+R_r(w),
\end{equation}
where the sum runs over the peripheral branches. The remaining spectrum lies uniformly in a disk of radius less than one. Thus, for some $q<1$,
\[ R_r(w)=\frac{1}{2\pi i} \int_{|\lambda|=q} \lambda^r(\lambda I-M(w))^{-1}\,d\lambda. \]
Uniform resolvent bounds, together with differentiation under the integral, show that $R_r$ and its derivative along the unit circle are $O(q^r)$. The same argument applies to $M^r$ on compact subsets of $\mathbb T\setminus E$.
	
Suppose first that all the phase conditions hold. Choose smooth cutoff functions $\chi_\zeta$, $\zeta\in E$, supported on sufficiently small disjoint arcs where \eqref{eq:spectral-decomposition} holds and equal to one near their respective critical points. Set
\[ \chi_0=1-\sum_{\zeta\in E}\chi_\zeta. \]
Then
\[ M^r=\chi_0M^r+ \sum_{\zeta\in E}\chi_\zeta M^r. \]
By the preceding resolvent estimates and the Sobolev--Wiener inequality
\[ \|F\|_{\mathcal W(\mathbb T)} \leq C\bigl(\|F\|_{L^2}+\|F'\|_{L^2}\bigr), \]
with Frobenius norms on the right, $\chi_0M^r$ and the localized remainders $\chi_\zeta R_r$ have uniformly bounded Wiener norms. Moreover, applying Lemma~\ref{lem:phase-contact} entrywise gives uniform Wiener bounds for each peripheral term $\chi_\zeta\lambda_j^rP_j$. Since $E$ is finite, summing these estimates yields \eqref{eq:matrix-wiener-criterion}.
	
Conversely, suppose that the phase condition fails for a peripheral branch $\lambda_j$ at some $\zeta\in E$. Since the corresponding Riesz projection $P_j$ is holomorphic near $\zeta$, we may choose a smooth cutoff $\chi$, equal to one near $\zeta$ and supported in that neighborhood. Using
\[ P_jM^r=\lambda_j^rP_j, \qquad \operatorname{tr}P_j=1, \]
we obtain
\[ \operatorname{tr}(\chi P_jM^r) =\chi\lambda_j^r. \]
The cutoff matrix $\chi P_j$, extended by zero, belongs to $\mathcal W(\mathbb T)$. By submultiplicativity of the Wiener norm and boundedness of the trace functional,
\[ \begin{aligned}
	\|\chi\lambda_j^r\|_{\mathcal W(\mathbb T)} &=\|\operatorname{tr}(\chi P_jM^r)\|_{\mathcal W(\mathbb T)}\\
		&\leq C\|\chi P_j\|_{\mathcal W(\mathbb T)} \|M^r\|_{\mathcal W(\mathbb T)}\\
		&\leq C'\|M^r\|_{\mathcal W(\mathbb T)},
	\end{aligned}\]
where $C'$ is independent of $r$. If $b_k$ is the first nonzero nonlinear phase coefficient, Lemma~\ref{lem:phase-contact}, with $p=1$, gives
\[ \|\chi\lambda_j^r\|_{\mathcal W(\mathbb T)} \geq cr^{1/k-1/(2m)}. \]
Consequently,
\[ \|M^r\|_{\mathcal W(\mathbb T)} \geq c'r^{1/k-1/(2m)}, \]
which proves \eqref{eq:matrix-growth}. In particular, \eqref{eq:matrix-wiener-criterion} fails.
\end{proof}

\subsection{Unimodular eigenvalue arcs}

The next lemma concerns a different me\-cha\-nism for growth of Wiener norms: a peripheral eigenvalue may remain unimodular on an open arc, rather than touching the unit circle at an isolated point.

\begin{lem}[Phase rigidity on a unimodular arc] \label{lem:unimodular-arc}
Let $M$ be a smooth matrix-valued function on $\mathbb T$ that extends holomorphically to a neighborhood of an open arc $J\subset\mathbb T$.
Suppose that $M$ has an algebraically simple analytic eigenvalue branch $\lambda$ on $J$ with $|\lambda(w)|=1$. Write
\[ \lambda(e^{it})=e^{i\theta(t)} \]
for a real-analytic choice of phase on a parametrizing interval. Uniform Wiener boundedness of the powers $M^r$ forces $\theta$ to be affine on that interval. More precisely, if $\theta''(t_0)\neq0$ at some point of the arc, there exists $c>0$ such that
\[ \|M^r\|_{\mathcal W(\mathbb T)}\geq cr^{1/2}  \qquad(r\geq1). \]
\end{lem}

\begin{proof}
If $\theta''(t_0)\neq0$, choose a small closed subarc on which $|\theta''(t)|\geq c_0>0$, and a nonzero smooth cutoff $\chi$ supported there.  Let $P$ be the analytic rank-one spectral projection for $\lambda$.  As in the preceding proof,
\[  \|\chi\lambda^r\|_{\mathcal W(\mathbb T)} \leq C\|M^r\|_{\mathcal W(\mathbb T)}. \]
The Fourier coefficients of $g_r(t)=\chi(t)e^{ir\theta(t)}$ are
\[ \widehat g_r(\ell)=\frac{1}{2\pi} \int\chi(t)e^{i(r\theta(t)-\ell t)}\,dt. \]
The second-derivative van der Corput estimate gives $\sup_\ell|\widehat g_r(\ell)|\leq Cr^{-1/2}$. On the other hand, Parseval gives $\sum_\ell|\widehat g_r(\ell)|^2=\|\chi\|_{L^2}^2>0$. Consequently,
\[ \|g_r\|_{\mathcal W(\mathbb T)} \geq\frac{\|\chi\|_{L^2}^2} {\sup_\ell|\widehat g_r(\ell)|} \geq cr^{1/2}. \]
This proves the asserted growth.  Uniform Wiener boundedness thus forces $\theta''\equiv0$ on the arc, so $\theta(t)=\theta_0+\nu t$.
\end{proof}

\begin{rem}
The affine-phase condition is also sufficient for the \emph{localized} contribution of a simple unimodular branch.  Indeed, if $\theta(t)=\theta_0+\nu t$, then for every smooth cutoff $\chi$ and smooth amplitude $p$ supported on the arc,
\[ \chi(t)p(t)\lambda(e^{it})^r =e^{ir\theta_0}\chi(t)p(t)e^{ir\nu t}. \]
The Fourier coefficients are samples of the rapidly decreasing Fourier transform of $\chi p$, translated by $r\nu$; their absolute sum is bounded uniformly in $r$, even when $\nu$ is not an integer.
\end{rem}

\begin{Prop}[Orthogonal row splitting] \label{prop:orthogonal-splitting}
Let
\[ Q=\begin{bmatrix}a&b\\c&d\end{bmatrix}\in O(2), \]
and define
\[ A=\begin{bmatrix}a&b\\0&0\end{bmatrix}, \qquad B=\begin{bmatrix}0&0\\c&d\end{bmatrix}. \]
Then, for every $(z,w)\in\mathbb T^2$, the matrix $zA+wB$ is unitary. In particular,
\[ \sup_{(z,w) \in \mathbb T^2}\sup_{n\ge0} \|(zA+wB)^n\|_2=1. \]

Nevertheless, $\mathcal S(A,B)$ is Lyapunov stable if and only if $Q$ is a signed permutation matrix. In that case it is neutrally stable; otherwise it is unstable. The same conclusions hold with $A$ and $B$ interchanged.
\end{Prop}

\begin{proof}
Since
\[ zA+wB = \begin{bmatrix}z&0\\0&w\end{bmatrix}Q, \]
the pencil is unitary whenever $(z,w)\in\mathbb T^2$. Consequently,
\[ \sup_{(z,w)\in\mathbb T^2}\sup_{m\geq0} \|(zA+wB)^m\|_2=1. \]
	
Let $\delta=\det Q\in\{-1,1\}$. Since $Q^{-1}=Q^T$, orthogonality gives
\[ a=\delta d,\qquad c=-\delta b, \qquad b^2+d^2=1. \]
	
Suppose first that $0<|d|<1$. The transfer matrix $T(w)=(I-wB)^{-1}A$ has rank one, with
\[ T(w)= \begin{bmatrix}
		a&b\\[1mm]
		\dfrac{acw}{1-dw}&\dfrac{bcw}{1-dw}
	\end{bmatrix}.\]
Its  eigenvalues are $0$ and  $\psi(w)$, where
\[ \begin{aligned}
		\psi(w) &=\operatorname{tr}T(w) =a+\frac{bcw}{1-dw}\\
		&=\delta d-\frac{\delta b^2w}{1-dw} =\delta\frac{d-w}{1-dw}.
	\end{aligned} \]
Thus $\psi$ is a nontrivial M\"obius automorphism of the unit disk, and $|\psi(w)|=1$ for every $w\in\mathbb T$.
	
Writing $\psi(e^{it})=e^{i\theta(t)}$, we have
\[ \theta'(t) =\frac{1-d^2}{1+d^2-2d\cos t}. \]
Since $d\neq0$, this derivative is not constant. In particular, $\theta''(t)\neq0$ at some point. Lemma~\ref{lem:unimodular-arc}, applied to the scalar function $\psi$, therefore gives
\[ \|\psi^m\|_{\mathcal W(\mathbb T)} \geq c\sqrt m \]
for all sufficiently large $m$.
	
Since $T(w)$ has rank one and $\operatorname{tr}T(w)=\psi(w)$, the Cayley--Hamilton theorem yields
\[ T(w)^m=\psi(w)^{m-1}T(w), \qquad m\geq1. \]
In particular, $[T(w)^m]_{12}=b\psi(w)^{m-1}$. Hence
\[ \begin{aligned}
		\|T^m\|_{\mathcal W} &\geq\|[T^m]_{12}\|_{\mathcal W}\\
		&=|b|\,\|\psi^{m-1}\|_{\mathcal W} \longrightarrow\infty,
	\end{aligned}\]
since $b^2=1-d^2>0$. By Theorem~\ref{WienerNormTheorem}, the system $\mathcal S(A,B)$ is Lyapunov unstable.
	
It remains to consider $d=0$ and $|d|=1$. If $d=0$, orthogonality gives $a=0$ and $|b|=|c|=1$. Writing $x_{i,j}=(u_{i,j},v_{i,j})^T$, the recurrence becomes
\[ u_{i,j}=b\,v_{i-1,j}, \qquad v_{i,j}=c\,u_{i,j-1}. \]
Since $|b|=|c|=1$, repeated substitution shows that each interior component has modulus bounded by the supremum of the boundary data. Thus the system is Lyapunov stable. Moreover,
\[ x_{n,n}=(bc)^{n-1}x_{1,1}, \qquad n\geq1. \]
Since $|bc|=1$, solutions with $x_{1,1}\neq0$ do not decay, and the system is neutrally stable.
	
Finally, if $|d|=1$, orthogonality gives $b=c=0$ and $|a|=1$. The recurrence decouples into
\[ u_{i,j}=a\,u_{i-1,j}, \qquad v_{i,j}=d\,v_{i,j-1}. \]
Both components remain uniformly bounded for bounded boundary data, but nondecaying solutions exist. Hence the system is again neutrally stable.
	
The cases $d=0$ and $|d|=1$ are precisely those for which $Q$ is a signed permutation matrix. This proves the classification. Finally, interchanging $A$ and $B$ corresponds to interchanging the lattice indices $i$ and $j$, so the last assertion follows by symmetry.
\end{proof}

\begin{ex} \label{unitary}
Consider the matrices
\[ A= \begin{bmatrix}
              -\frac{3}{5} & \frac{4}{5}\\
                               0 & 0 
\end{bmatrix},
\qquad
B =  \begin{bmatrix}
          0&0\\
        \frac{4}{5} & \frac{3}{5}
\end{bmatrix}. \]

Here
\[ zA+wB=
\begin{bmatrix}
	z&0\\
	0&w
\end{bmatrix}Q,  \qquad
Q=\begin{bmatrix}
-\frac35&\frac45\\[.05in]
\frac45&\frac35
\end{bmatrix}.\]
which is unitary whenever $|z|=|w|=1$. Since $Q$ is not a signed permutation matrix, Proposition~\ref{prop:orthogonal-splitting} shows that $\mathcal S(A,B)$ is unstable.
\end{ex}

\section{Triangular matrices}
\label{triangular}

We now turn to the case in which $A, B\in {\cal M}_2(\mathbb{C})$ have a common eigenvector. By Remark~\ref{invariance} we may assume that $A$ and $B$ are upper triangular.

\begin{theo}[Stability of upper triangular $2\times2$ systems] \label{UpperTriangular}
Let
\[ A=\begin{bmatrix}a&c\\0&d\end{bmatrix}, \qquad B=\begin{bmatrix}b&e\\0&f\end{bmatrix}, \]
where $a,b,c,d,e,f\in\mathbb C$, and consider the FM system $\mathcal S(A,B)$ with arbitrary bounded boundary data.

Define
\[ \alpha=|a|+|b|, \qquad \beta=|d|+|f|, \qquad \kappa=e(a-d)+c(f-b). \]
Then the following classification holds.

\begin{enumerate}
\item[(a)] If $\alpha<1$ and $\beta<1$, then $\mathcal S(A,B)$ is asymptotically stable.

\item[(b)] If $\alpha>1$ or $\beta>1$, then $\mathcal S(A,B)$ is unstable.

\item[(c)] Suppose $\alpha<1$ and $\beta=1$. Then $\mathcal S(A,B)$ is neutrally stable.

\item[(d)] Suppose $\alpha=1$ and $\beta\leq 1$.

\begin{enumerate}
\item[(d1)] If $ab=0$, then $\mathcal S(A,B)$ is neutrally stable if and only if
\[ \begin{cases}
        \kappa=0, &\text{if }(a,b)\ne(d,f),\\
        c=e=0, &\text{if }(a,b)=(d,f).
\end{cases} \]

\item[(d2)] If $ab\ne0$, set
\[ \gamma=\frac{d\overline a}{|a|} +\frac{f\overline b}{|b|}.\]
If $\gamma\ne1$, then $\mathcal S(A,B)$ is neutrally stable for arbitrary $c$ and $e$.

If $\gamma=1$, then $\mathcal S(A,B)$ is neutrally stable if and only if
\[ \begin{cases}
	\kappa=0, &\text{if }(a,b)\ne(d,f),\\
	c=e=0, &\text{if }(a,b)=(d,f).
\end{cases}\]
\end{enumerate}
\end{enumerate}
In all cases not classified as asymptotically or neutrally stable above, the system is unstable.
\end{theo}

\begin{proof}
Write
\[ A=\begin{bmatrix}a&c\\0&d\end{bmatrix}, \qquad B=\begin{bmatrix}b&e\\0&f\end{bmatrix},
\qquad x_{i,j}=\begin{bmatrix}u_{i,j}\\v_{i,j}\end{bmatrix}. \]
The recurrence becomes
\begin{align}
u_{i,j}&=au_{i-1,j}+bu_{i,j-1} +cv_{i-1,j}+ev_{i,j-1}, \label{tri:u}\\
v_{i,j}&=dv_{i-1,j}+fv_{i,j-1}. \label{tri:v}
\end{align}
The lower component satisfies the scalar FM recurrence ${\cal S}(d,f)$, while setting all lower-component boundary data to zero reduces the upper component to ${\cal S}(a,b)$. Hence Lyapunov stability requires
\[ \alpha\leq1,\qquad \beta\leq1. \]
Moreover, since
\[ \rho_{\mathbb T}(A,B)=\max\{\alpha,\beta\},\]
Theorem~\ref{thm:spectral-criterion} gives asymptotic stability when $\alpha,\beta<1$, and instability when either exceeds one.

Suppose $\alpha<1$ and $\beta\leq1$. For boundary data bounded by $\delta$, induction in \eqref{tri:v} gives $|v_{i,j}|\leq\delta$. Equation \eqref{tri:u} then gives
\[ |u_{i,j}|\leq \max\left\{\delta,\frac{|c|+|e|}{1-\alpha}\delta\right\}.\]
Thus the system is Lyapunov stable, and is neutrally stable if $\beta=1$.

It remains to consider $\alpha=1$ and $\beta\leq1$. In this regime, the critical upper scalar recurrence has bounded nondecaying solutions, so every
Lyapunov-stable system is neutrally stable.

\emph{Case 1: $ab=0$.}
After interchanging the lattice directions if necessary and applying a unimodular scaling, we may assume $a=0$ and $b=1$.

Suppose first that $f\ne1$. Set the upper-component boundary data to zero and choose $v_{0,j}=1$, $v_{i,0}=0$. Then
\[ v_{1,j}=\frac{d(1-f^j)}{1-f}, \]
and summing the upper recurrence along the first interior row gives
\[ u_{1,j} =j\left(c+\frac{ed}{1-f}\right)+O(1). \]
Thus Lyapunov stability requires
\[ c+\frac{ed}{1-f}=0, \]
which is equivalent to $\kappa=0$.

If $f=1$, then $\beta\leq1$ forces $d=0$, so $(a,b)=(d,f)=(0,1)$. Choosing $v_{0,j}=1$ and all other boundary components zero gives $u_{1,j}=jc$.
Once $c=0$, choosing $v_{1,0}=1$ and all other boundary components zero gives $u_{1,j}=je$. Hence stability requires $c=e=0$.

These conditions are also sufficient. If $(a,b)\ne(d,f)$ and $\kappa=0$, then $A$ and $B$ commute. Since at least one of them has distinct diagonal entries, they are simultaneously diagonalizable. If $(a,b)=(d,f)$ and $c=e=0$, they are already diagonal. In either case the system reduces to two Lyapunov-stable scalar FM recurrences.

\emph{Case 2: $ab\ne0$.}
By the unimodular rescalings
\[ A\longmapsto \frac{\overline a}{|a|}A, \qquad B\longmapsto \frac{\overline b}{|b|}B, \]
we may assume
\[ a,b>0,\qquad a+b=1. \]

Under these rescalings, the condition $\gamma\ne1$ becomes $d+f\ne1$. Suppose first that $d+f\ne1$. For the transfer matrices $T$ and $U$ defined in \eqref{eq:transfer-matrices}, the diagonal entries are
\[ \frac{a}{1-bw},\quad \frac{d}{1-fw}, \qquad \frac{b}{1-az},\quad \frac{f}{1-dz}, \]
respectively, with removable continuation understood in the endpoint cases.

All four functions have modulus at most one on the unit circle. Each nonconstant peripheral branch has an isolated point of quadratic contact; the remaining branches are either strictly contractive, identically zero, or unimodular constants.

The first diagonal entry of $T$ is unimodular only at $w=1$, and the first diagonal entry of $U$ only at $z=1$. The assumption $d+f\ne1$ therefore
ensures that their diagonal eigenvalues are distinct at every peripheral point. The corresponding spectral projections are holomorphic near these points.

The transfer matrices extend holomorphically across the unit circle. Indeed, any apparent boundary singularity in an off-diagonal entry is removable: if $|f|=1$, then $d=0$ and the factor $1-fw$ cancels in $T_{12}$; the analogous cancellation holds in $U_{12}$ when $|d|=1$.

Lemma~4.1 gives uniformly bounded Wiener norms for the localized powers of all nonconstant peripheral branches. Unimodular constant branches also contribute uniformly bounded terms, while the remaining spectral contributions decay exponentially. Using the local spectral decompositions
and a finite partition of unity, we obtain
\[ \sup_{m\geq1}\|T^m\|_{\mathcal W}<\infty, \qquad \sup_{m\geq1}\|U^m\|_{\mathcal W}<\infty. \]
Theorem~3.1 proves Lyapunov stability.

Finally, suppose $d+f=1$. Since $|d|+|f|\leq1$, necessarily $d,f\geq0$. Recall that $a,b>0$ and $a+b=1$.

We first show that Lyapunov stability requires $c+e=0$. Choose lower-component boundary data identically equal to one and upper-component
boundary data equal to zero. Then $v_{i,j}=1$ throughout the lattice, and
\[ u_{i,j}=(c+e)y_{i,j}, \]
where
\[ y_{i,j}=ay_{i-1,j}+by_{i,j-1}+1 \]
has zero boundary data. Since $a,b>0$ and $a+b=1$, induction gives
\[ y_{i,j}\geq\min(i,j). \]
Thus $y_{i,j}$ is unbounded, and Lyapunov stability requires
\[ c+e=0. \]

Suppose first that $(a,b)\ne(d,f)$. Since $a+b=d+f=1$, we have $a\ne d$ and
\[ \kappa=e(a-d)+c(f-b) =(a-d)(c+e). \]
Hence stability requires $\kappa=0$. Conversely, $\kappa=0$ implies that $A$ and $B$ commute. Since $a\ne d$, the matrix $A$ has distinct eigenvalues, so $A$ and $B$ are simultaneously diagonalizable. The resulting scalar systems are Lyapunov stable, and at least one is not asymptotically stable. Thus the original system is neutrally stable.

It remains to consider $(a,b)=(d,f)$. The necessary condition $c+e=0$ gives
\[ A=\begin{bmatrix}a&c\\0&a\end{bmatrix}, \qquad B=\begin{bmatrix}b&-c\\0&b\end{bmatrix}. \]
The transfer matrix $T(w)=(I-wB)^{-1}A$ is therefore
\[ T(w)=
\begin{bmatrix}
	\dfrac{a}{1-bw} &
	\dfrac{c(1-w)}{(1-bw)^2}\\[6pt]
	0 & \dfrac{a}{1-bw}
\end{bmatrix}.\]
Since the diagonal entries coincide,
\[ [T(w)^m]_{12} =\frac{cm\,a^{m-1}(1-w)} {(1-bw)^{m+1}}. \]

To show that stability requires $c=0$, set $w_m=e^{i/\sqrt m}$. Then
\[ |1-w_m|\asymp m^{-1/2} \]
and
\[ \begin{aligned}
	|1-bw_m|^2
	&=a^2+2b\left(1-\cos\frac1{\sqrt m}\right)\\
	&\leq a^2+\frac bm.
\end{aligned}\]
Consequently,
\[ \begin{aligned}
	|[T(w_m)^m]_{12}| &=\frac{|c|m\,a^{m-1}|1-w_m|} {|1-bw_m|^{m+1}}\\
	&\geq C|c|\sqrt m \left(1+\frac{b}{a^2m}\right)^{-(m+1)/2}\\
	&\geq C'|c|\sqrt m,
\end{aligned} \]
where $C,C'>0$ are independent of $m$.

Taking the spectral norm in the definition of the matrix Wiener norm, we obtain
\[ \|T^m\|_{\mathcal W} \geq |[T(w_m)^m]_{12}| \geq C'|c|\sqrt m. \]
Thus, if $c\ne0$, the Wiener norms of $T^m$ are unbounded. By Theorem~\ref{WienerNormTheorem}, the system is Lyapunov unstable.

Therefore, Lyapunov stability requires $c=0$, and hence $e=0$. Conversely, if $c=e=0$, the matrices are diagonal and both scalar subsystems are neutrally stable. This completes the resonant case and the proof.
\end{proof}

\begin{ex}[Resonant and nonresonant triangular pairs]
Consider the matrices
\[ A=\begin{bmatrix}
		\frac12&1\\
		0&\frac12
	\end{bmatrix}, \qquad
	B_{\pm}=\begin{bmatrix}
		\frac12&-1\\
		0&\pm\frac12
	\end{bmatrix}. \]
For both pairs, the diagonal scalar systems are critical, since $\alpha=\beta=1$. Nevertheless, their stability properties are different.
	
For $\mathcal S(A,B_-)$, we have
\[ \gamma=d+f=\frac12-\frac12=0\ne1. \]
Thus, by Theorem~\ref{UpperTriangular}(d2), the system is neutrally stable, despite the nonzero off-diagonal entries. Moreover, $A$ and $B_-$ do not commute.
	
For $\mathcal S(A,B_+)$, however,
\[ \gamma=d+f=\frac12+\frac12=1, \]
so the pair is resonant, with identical diagonal pairs. Although $A$ and $B_+$ commute, the condition $c=e=0$ is not satisfied. Hence, by Theorem~\ref{UpperTriangular}(d2), the system is Lyapunov unstable.
	
Interestingly, this instability occurs even though both spectral conditions (SC1) and (SC2) hold. Indeed,
\[ zA+wB_+ =\frac{z+w}{2}I+ (z-w)\begin{bmatrix}
		0&1\\0&0
	\end{bmatrix}, \]
so
\[ \rho_{\mathbb T}(A,B_+) =\max_{|z|=|w|=1}\frac{|z+w|}{2}=1. \]
Moreover, equality occurs only when $z=w$, in which case $zA+wB_+=zI$. Thus every unimodular eigenvalue of the pencil is semisimple.
	
This example shows that resonant coupling can cause instability even for commuting matrices satisfying the critical spectral conditions, whereas nonresonant coupling may preserve neutral stability without commutativity.
\end{ex}

\section{Complete stability classification for $2\times 2$ systems} \label{sec:2x2-classification}

We now complete the classification of $2\times2$ Fornasini--Marchesini systems. The simultaneously triangularizable case was treated in Section~\ref{triangular}. We first show that, for pairs without a common eigenvector, the toral spectral bound itself forces the coefficient matrices to be strictly Schur stable.

\begin{Prop}[Strict axial spectral radii] \label{NoEig}
Let $A,B\in {\cal M}_2(\mathbb C)$ have no common eigenvector. If $\rho_{\mathbb T}(A,B)\leq 1$, then
\[ \rho(A)<1,\qquad \rho(B)<1. \]
\end{Prop}

\medskip

\begin{proof}
By the subharmonicity of the spectral radius for holomorphic matrix-valued functions \cite{Ve68}, the maximum principle gives
\[ \rho(A+wB)\leq1\qquad(|w|\leq1). \]
Suppose that $A$ has an eigenvalue $\lambda$ with $|\lambda|=1$. We first show that
\[ \det(\lambda I-A-wB)\equiv0. \]
If $\lambda$ is simple, it extends to an analytic eigenvalue branch $\lambda(w)$ near $w=0$. Since $|\lambda(w)|\leq1$ and $|\lambda(0)|=1$, the maximum modulus principle gives $\lambda(w)\equiv\lambda$, and the determinant identity follows. If $\lambda$ is repeated, then $\operatorname{tr}A=2\lambda$. Since $|\operatorname{tr}(A+wB)|\leq2$ for $|w|\leq1$, the maximum modulus principle implies $\operatorname{tr}(A+wB)\equiv2\lambda$. Both eigenvalues of $A+wB$ lie in the closed unit disk and have sum $2\lambda$; hence both equal $\lambda$. The determinant identity follows in this case as well.

If $A$ has distinct eigenvalues, choose a basis in which
\[ A=\begin{bmatrix}\lambda&0\\0&\mu\end{bmatrix}, \qquad B=\begin{bmatrix}b_{11}&b_{12}\\b_{21}&b_{22}\end{bmatrix},
\quad\mu\ne\lambda. \]
The determinant identity reads
\[ -w(\lambda-\mu)b_{11}+w^2\det B\equiv0. \]
Thus $b_{11}=0$ and $\det B=0$, so $b_{12}b_{21}=0$. It follows that $B$ is upper or lower triangular in this basis, and $A$ and $B$ share an eigenvector.

If $A$ has a repeated eigenvalue, either $A=\lambda I$, in which case the matrices plainly share an eigenvector, or we may choose a basis in which
\[ A=\begin{bmatrix}\lambda&1\\0&\lambda\end{bmatrix}. \]
Then
\[ \det(\lambda I-A-wB)=-wb_{21}+w^2\det B\equiv0, \]
so $b_{21}=0$. Hence $A$ and $B$ share the eigenvector $e_1$. This contradicts the hypothesis in every case, and therefore $\rho(A)<1$. Interchanging $A$ and $B$ proves $\rho(B)<1$.
\end{proof}

In particular, for a pair with no common eigenvector, $\rho(A)=1$ or $\rho(B)=1$ forces $\rho_{\mathbb T}(A,B)>1$, and hence instability by the spectral criterion.

\begin{theo}[Classification of $2\times2$ FM systems] \label{thm:2x2-classification}
Let $A,B\in{\cal M}_2(\mathbb C)$. Then the following classification holds for $\mathcal S(A,B)$.
	
\smallskip
	
\begin{enumerate}
	\item[(a)] The system is asymptotically stable if and only if $\rho_{\mathbb T}(A,B)<1$. 
		
	\item[(b)] If $\rho_{\mathbb T}(A,B)>1$, then the system is unstable.
		
	\item[(c)] \label{case:2x2-critical} Suppose $\rho_{\mathbb T}(A,B)=1$. Then $\mathcal S(A,B)$ is neutrally stable if and only if one of the following conditions holds.
		
	\begin{enumerate}
		\item[(c1)] \label{case:2x2-triangular} The matrices $A$ and $B$ have a common eigenvector, and their simultaneous upper triangular forms satisfy the upper triangular stability criterion.
			
		\item[(c2)] \label{case:2x2-nontriangular} The matrices $A$ and $B$ have no common eigenvector. For the transfer matrices $T$ and $U$ defined in \eqref{eq:transfer-matrices}, set
		\begin{equation}\label{eq:critical-sets}
			E_T=\{w\in\mathbb T:\rho(T(w))=1\}, \qquad E_U=\{z\in\mathbb T:\rho(U(z))=1\}.
		\end{equation}
			Then one of the following conditions holds:
		\begin{enumerate}
			\item[(i)] \label{case:2x2-nilpotent} $A^2=B^2=0$.
				
			\item[(ii)] \label{case:2x2-isolated} Both $E_T$ and $E_U$ are finite, and every unimodular eigenvalue of $M(\zeta)$, for $M\in\{T,U\}$ and $\zeta\in E_M$, is algebraically simple.
				
			For each corresponding local analytic eigenvalue branch $\lambda$, either
			\[ -\log|\lambda(\zeta e^{it})| =at^2+O(t^3),\qquad a>0, \]
			or
			\[\begin{aligned}
				-\log|\lambda(\zeta e^{it})| &=at^4+O(t^5),\qquad a>0,\\
				\arg\lambda(\zeta e^{it}) &=\theta_0+\nu t+O(t^4), \qquad \nu\in\mathbb R.
				\end{aligned} \]
		\end{enumerate}
    \end{enumerate}
\end{enumerate}
\end{theo}

\medskip

We now complete the proof of the classification. The only case not already covered by the spectral criterion and Theorem~\ref{UpperTriangular} is that of a pair with no common eigenvector. Proposition~\ref{NoEig} already gives the strict axial bounds. We begin with two auxiliary results for this case.

\begin{lem}[Peripheral transfer eigenvalues] \label{lem:7-peripheral-transfer}
Let $A,B\in {\cal M}_2(\mathbb C)$ have no common eigenvector, and assume $\rho_{\mathbb T}(A,B)\le1$. Let $T$ and $U$ be the transfer matrices defined in \eqref{eq:transfer-matrices}. Then
\[ \rho(T(w))\le1,\qquad \rho(U(z))\le1 \qquad (w,z\in\mathbb T). \]
If either transfer matrix has a repeated unimodular eigenvalue at a point of the unit circle, then $\mathcal S(A,B)$ is not Lyapunov stable.
\end{lem}

\medskip

\begin{proof}
Proposition~\ref{NoEig} gives $\rho(A)<1$ and $\rho(B)<1$. These strict axial bounds make $T$ and $U$ holomorphic on neighborhoods of $\overline{\mathbb D}$. By the subharmonicity of the spectral radius of a holomorphic matrix family and the maximum principle applied successively to $z$ and $w$, the definition of $\rho_{\mathbb T}$ implies
\begin{equation}\label{eq:7-bidisk-bound}
 \rho(zA+wB)\leq1\qquad (|z|,|w|\leq1).
\end{equation}
Suppose $T(w_0)$ had an eigenvalue $\lambda$ with $|\lambda|>1$ at $w_0\in\mathbb T$. Since $T(w_0)=(I-w_0B)^{-1}A$, we have
\[ 0=\det(\lambda I-T(w_0)) =\frac{\lambda^2}{\det(I-w_0B)} \det(I-\lambda^{-1}A-w_0B). \]
Thus, setting $z_0=\lambda^{-1}\in\mathbb D$, we obtain
\[ \det(I-z_0A-w_0B)=0, \]
so $z_0A+w_0B$ has eigenvalue $1$. The subharmonic function $z\mapsto\rho(zA+w_0B)$ is at most one on $\overline{\mathbb D}$ by \eqref{eq:7-bidisk-bound}, and attains one at an interior point. The maximum principle would force it to be identically one, in contradiction to its value $\rho(B)<1$ at $z=0$. Hence $\rho(T(w))\leq1$ on the circle. The same argument, with the roles of $A$ and $B$ interchanged, applies to $U$.

Suppose next that $T(w_0)$ has a repeated eigenvalue $\lambda$ with $|\lambda|=1$. If it were diagonalizable, the $2\times2$ matrix $T(w_0)$ would equal $\lambda I$. It would follow that
\[ A=\lambda(I-w_0B), \]
so $A$ and $B$ would commute, contrary to the assumption that they have no common eigenvector. Therefore $T(w_0)$ has a nontrivial Jordan block, and $\|T(w_0)^r\|$ grows at least linearly in $r$. But point evaluation on the circle is bounded by the Wiener norm:
\[  \|T(w_0)^r\|\leq\|T^r\|_{\mathcal W}. \]
Theorem~\ref{WienerNormTheorem} then rules out Lyapunov stability. The proof for $U$ is identical.
\end{proof}

\begin{Prop}[Infinite critical sets] \label{prop:7-infinite-critical}
Let $A,B\in {\cal M}_2(\mathbb C)$ have no common eigenvector, and suppose $\rho_{\mathbb T}(A,B)=1$. Let $E_T,E_U$ be the critical sets defined in \eqref{eq:critical-sets}. If $\mathcal S(A,B)$ is Lyapunov stable and at least one of $E_T,E_U$ is infinite, then
\begin{equation}\label{eq:7-nilpotent-alternative}
 A^2=B^2=0,\qquad |\operatorname{tr}(AB)|=1.
\end{equation}
Conversely, any pair satisfying \eqref{eq:7-nilpotent-alternative} is neutrally stable.
\end{Prop}

\medskip

\begin{proof}
Suppose that $\mathcal S(A,B)$ is Lyapunov stable. By symmetry, it suffices to consider the case where $E_T$ is infinite. Theorem~\ref{WienerNormTheorem} gives
\begin{equation}\label{eq:7-wiener-power-bound}
 \sup_{r\geq1}\|T^r\|_{\mathcal W}<\infty.
\end{equation}
Let $w_0\in\mathbb T$ be an accumulation point of $E_T$. By continuity, $w_0\in E_T$. Lemma~\ref{lem:7-peripheral-transfer} shows that the unimodular eigenvalues of $T(w_0)$ are algebraically simple. Choose one such eigenvalue $\lambda_0$ and its holomorphic eigenvalue branch $\lambda(w)$ on a small neighborhood of $w_0$. After passing to a subsequence of points of $E_T$ tending to $w_0$, we may assume that
\[  |\lambda(w)|=1 \]
at infinitely many points of the neighboring unit-circle arc. (The other eigenvalue branch is either strictly inside the unit disk at $w_0$ or is another simple peripheral branch; in the latter case one chooses a subsequence corresponding to one branch.) Since $t\mapsto |\lambda(w_0e^{it})|^2-1$ is real analytic and has accumulating zeros, it vanishes on an open arc $J$ about $w_0$.

Write $\lambda(e^{it})=e^{i\theta(t)}$ on a parametrizing interval of $J$. By \eqref{eq:7-wiener-power-bound} and the phase-rigidity lemma of Section~\ref{sec:wiener-critical} (Lemma~\ref{lem:unimodular-arc}), the real-analytic phase is affine:
\[ \theta(t)=\theta_0+\nu t,\qquad \nu\in\mathbb R. \]
Thus, on a possibly smaller arc,
\begin{equation}\label{eq:7-power-branch}
 \lambda(w)=c w^\nu,\qquad |c|=1,
\end{equation}
where a holomorphic branch of $w^\nu$ has been chosen near the arc.

For the $2\times2$ transfer matrix, a direct calculation gives
\begin{equation}\label{eq:7-characteristic}
 d(w)\lambda^2-n(w)\lambda+\det A=0,
\end{equation}
where
\begin{align}
 d(w)&=\det(I-wB)  =1-w\operatorname{tr}B+w^2\det B,\label{eq:7-d}\\
 n(w)&=\operatorname{tr}A +w\bigl(\operatorname{tr}(AB)
              -\operatorname{tr}A\operatorname{tr}B\bigr).
 \label{eq:7-n}
\end{align}
Substituting \eqref{eq:7-power-branch} gives
\begin{equation}\label{eq:7-algebraic-identity}
 c^2w^{2\nu}d(w)-cw^\nu n(w)+\det A=0.
\end{equation}
Choose an open interval of arguments strictly inside $J$. Each term in \eqref{eq:7-algebraic-identity} is holomorphic on the sector consisting of points with these arguments and positive modulus, using the same branch of the logarithm. The identity theorem extends \eqref{eq:7-algebraic-identity} from the arc to this sector. We may therefore let $w$ tend radially to zero.

If $\nu<0$, the term $c^2w^{2\nu}d(w)$ dominates the others, because $d(0)=1$; this is impossible. If $\nu=0$, taking $w\to0$ gives
\[  c^2-c\operatorname{tr}A+\det A=0, \]
so $c$ is an eigenvalue of $A$, contradicting $\rho(A)<1$ and $|c|=1$. Hence $\nu>0$. Taking $w\to0$ now yields $\det A=0$. Since $c w^\nu\neq0$ on the sector, \eqref{eq:7-algebraic-identity} reduces to
\begin{equation}\label{eq:7-dn-identity}
 n(w)=cw^\nu d(w).
\end{equation}
In particular $n(0)=0$, so $\operatorname{tr}A=0$. By \eqref{eq:7-n},
\[  n(w)=w\operatorname{tr}(AB). \]
This polynomial is not identically zero, by \eqref{eq:7-dn-identity}. Comparing the orders of vanishing as $w\to0$ in \eqref{eq:7-dn-identity} gives
\[ \nu=1,\qquad \operatorname{tr}(AB)=c. \]
It then follows that $d(w)\equiv1$, and hence
\[ \operatorname{tr}B=\det B=0. \]
Together with $\operatorname{tr}A=\det A=0$, the Cayley--Hamilton theorem gives $A^2=B^2=0$. Since $|c|=1$, we have $|\operatorname{tr}(AB)|=1$. If $E_U$ is infinite, the proof is identical with $A$ and $B$ interchanged.

Conversely, suppose \eqref{eq:7-nilpotent-alternative} holds and write $\tau=\operatorname{tr}(AB)$, so $|\tau|=1$. Because $A^2=B^2=0$,
\[ T(w)=A+wBA,\qquad U(z)=B+zAB. \]
Both are singular $2\times2$ matrices, with
\[ \operatorname{tr}T(w)=\tau w,\qquad  \operatorname{tr}U(z)=\tau z.\]
By Cayley--Hamilton,
\[  T(w)^r=(\tau w)^{r-1}T(w),\qquad U(z)^r=(\tau z)^{r-1}U(z)\qquad(r\geq1). \]
Consequently,
\[ \sup_{r\geq1}\|T^r\|_{\mathcal W}<\infty, \qquad \sup_{r\geq1}\|U^r\|_{\mathcal W}<\infty.
\]
Theorem~\ref{WienerNormTheorem} proves Lyapunov stability. Finally, since $\operatorname{tr}(zA+wB)=0$ and $\det(zA+wB)=-zw\tau$, the eigenvalues of $zA+wB$ are the two square roots of $zw\tau$. Thus $\rho_{\mathbb T}(A,B)=1$, so the system is not asymptotically stable. It is therefore neutrally stable.
\end{proof}

\begin{proof}[Proof of Theorem~\ref{thm:2x2-classification}]
The assertions for $\rho_{\mathbb T}(A,B)<1$ and $\rho_{\mathbb T}(A,B)>1$ follow from Theorem~\ref{thm:spectral-criterion}. We therefore assume $\rho_{\mathbb T}(A,B)=1$.

If $A$ and $B$ have a common eigenvector, they are simultaneously upper triangularizable, and Theorem~\ref{UpperTriangular} gives exactly alternative~(c1).

Suppose next that $A$ and $B$ have no common eigenvector. Since $\rho_{\mathbb T}(A,B)=1$, Proposition~\ref{NoEig} implies $\rho(A)<1$ and $\rho(B)<1$ independently of Lyapunov stability. It remains to classify these pairs.

By Lemma~\ref{lem:7-peripheral-transfer}, the transfer matrices $T$ and $U$ have spectral radius at most one on the unit circle. Moreover, a repeated unimodular eigenvalue of either transfer matrix forces instability. Consequently, all peripheral eigenvalues of a Lyapunov-stable pair in this class are algebraically simple.

If $E_T$ or $E_U$ is infinite, Proposition~\ref{prop:7-infinite-critical} shows that Lyapunov stability is possible only in the exceptional nilpotent case
\[ A^2=B^2=0,\qquad|\operatorname{tr}(AB)|=1. \]
Conversely, that proposition proves neutral stability in this case.

Suppose now that both critical sets are finite. If either transfer matrix has a repeated unimodular eigenvalue at a critical point, Lemma~\ref{lem:7-peripheral-transfer} gives instability. Otherwise, all critical eigenvalues are algebraically simple. The finite-critical-set Wiener theorem of Section~\ref{sec:wiener-critical} (Theorem~\ref{thm:finite-critical}), applied to both $T$ and $U$, together with Theorem~\ref{WienerNormTheorem}, shows that Lyapunov stability is equivalent to
\[  b_2=b_3=\cdots=b_{2m-1}=0 \]
for every critical eigenvalue branch of both transfer matrices.

We claim that Lyapunov stability forces $m\le 2$ at every isolated critical point. Fix a peripheral eigenvalue branch $\lambda$ of $T$ at $w_0\in E_T$,
and set $z_0=\lambda(w_0)^{-1}\in\mathbb T$. Write
\[ F(z,w)=\det(I-zA-wB) =1-\alpha z-\beta w+pz^2+qw^2+\gamma zw, \]
where
\[ \alpha=\operatorname{tr}A,\qquad \beta=\operatorname{tr}B,\qquad p=\det A,\qquad q=\det B,\qquad \gamma=\alpha\beta-\operatorname{tr}(AB). \]

Since $\lambda$ is analytic and nonzero near $w_0$, we may define an analytic function $f$ near zero by
\[ \lambda(w_0e^v)=z_0^{-1}e^{-f(v)}, \qquad f(0)=0. \]
The characteristic equation then gives
\[ F(z_0e^{f(v)},w_0e^v)=0. \]
Since $|\lambda(w_0e^{it})|\le 1$, with equality at $t=0$, we have $s:=f'(0)\in\mathbb R$. If the contact order is $2m$, the phase-flatness conditions imply
\[ f(v)=sv+O(v^{2m}). \]

Now define
\[ G(v)=F(z_0e^{sv},w_0e^v).\]
The preceding identities imply
\[ G(v)=O(v^{2m}).\]
On the other hand,
\[ \begin{aligned}
G(v)={}&1-\alpha z_0e^{sv}-\beta w_0e^v +pz_0^2e^{2sv}\\
      &+qw_0^2e^{2v} +\gamma z_0w_0e^{(s+1)v}.
\end{aligned}\]
Thus $G$ is a linear combination of at most six distinct exponentials. If $m\ge 3$, then $G(v)=O(v^6)$, so its first six Taylor coefficients vanish. After combining terms with coincident exponents, the Vandermonde determinant implies that $G\equiv 0$.

Since $s$ is real, this gives
\[ F(z_0e^{ist},w_0e^{it})=0 \]
for all sufficiently small real $t$. Hence $E_T$ is infinite, contrary to our assumption. Therefore $m\le 2$. The same argument applies to peripheral branches of $U$ upon interchanging $A$ and $B$.

Consequently, every critical branch of a Lyapunov-stable system has either quadratic contact ($m=1$), for which the phase condition is vacuous, or quartic contact ($m=2$), for which $b_2=b_3=0$. These are precisely the two possibilities in alternative (c2)(ii).

Conversely, either of these two conditions satisfies the phase-flatness criterion of Theorem~4.2. If they hold for every peripheral branch of both $T$ and $U$, then Theorem~3.1 gives Lyapunov stability.

Finally, no Lyapunov-stable pair with $\rho_{\mathbb T}(A,B)=1$ can be asymptotically stable. Indeed, choose $(z_0,w_0)\in\mathbb T^2$ and $v\neq0$ such that
\[ (z_0A+w_0B)v=\lambda v,\qquad|\lambda|=1. \]
Then
\[  x_{i,j}=\lambda^{i+j}z_0^{-i}w_0^{-j}v \]
solves the FM recurrence, has bounded boundary data, and does not tend to zero in the sense of Pringsheim. Every Lyapunov-stable system at the critical spectral boundary is therefore neutrally stable. This completes the classification.
\end{proof}

Although Theorem~\ref{thm:2x2-classification} gives a complete classification, its phase conditions require local expansions of critical eigenvalue branches. We now give an equivalent test involving only the characteristic polynomial and finitely many explicit expressions. In particular, no eigenvalue expansions are needed.

\begin{cor}[Algebraic criterion for $2\times2$ systems] \label{cor:algebraic-criterion}
Let $A,B\in{\cal M}_2(\mathbb C)$ have no common eigenvector and suppose $\rho_{\mathbb T}(A,B)=1$. Define
\[ \begin{aligned}
		\alpha&=\operatorname{tr}A,& \beta&=\operatorname{tr}B,\\
		p&=\det A,& q&=\det B,\\
		\gamma&=\alpha\beta-\operatorname{tr}(AB),
	\end{aligned}\]
and
\[ F(z,w)=\det(I-zA-wB) =1-\alpha z-\beta w+pz^2+qw^2+\gamma zw. \]
	
Let
\[ Z=\{(z,w)\in\mathbb T^2:F(z,w)=0\}. \]
	
Then $\mathcal S(A,B)$ is neutrally stable if and only if one of the following conditions holds:
\begin{enumerate}
	\item[(a)] \label{case:algebraic-nilpotent} $A^2=B^2=0$.
		
	\item[(b)] \label{case:algebraic-isolated} The set $Z$ is finite, and for every $(z_0,w_0)\in Z$,
	\[ F_z(z_0,w_0)F_w(z_0,w_0) \ne0. \]
	Set
	\[ L=z_0F_z(z_0,w_0),\qquad s=-\frac{w_0F_w(z_0,w_0)}{L}, \]
	and, for $j=2,3,4$, define
	\begin{equation}\label{eq:algebraic-Rj}
		\begin{aligned}
			R_j={}&-\alpha z_0s^j-\beta w_0 +pz_0^2(2s)^j+qw_0^2\,2^j +\gamma z_0w_0(s+1)^j.
		\end{aligned}
	\end{equation}
At each such point, at least one of the following conditions holds:
\begin{equation}\label{eq:algebraic-quadratic}
	\operatorname{Re}\left(R_2/L\right)>0,
\end{equation}
or
\begin{equation}\label{eq:algebraic-quartic}
	R_2=R_3=0,\qquad \operatorname{Re}\left(R_4/L\right)<0.
\end{equation}

\end{enumerate}
\end{cor}

\medskip

\begin{proof}
By Proposition~\ref{NoEig}, $\rho(A)<1$ and $\rho(B)<1$. Lemma~\ref{lem:7-peripheral-transfer} shows that the transfer matrices $T$ and $U$
have spectral radius at most one on the respective unit circles. The same bounds hold on the closed unit disks by the subharmonic maximum principle.

We first relate the toral zeros of $F$ to the critical sets. Since
\[ F(z,w)=\det(I-wB)\det(I-zT(w)), \]
we have
\[ E_T=\{w\in\mathbb T:\text{there exists }z\in\mathbb T \text{ with }F(z,w)=0\}. \]
The analogous identity holds for $E_U$ by factoring first with $I-zA$. Since $\det(I-wB)\ne0$ on $\mathbb T$, $F(\cdot,w)$ is not the zero polynomial in $z$; it has at most two roots for each $w$. The same is true with $z$ and $w$ interchanged. Hence $Z$ is finite if and only if both critical sets are finite.

If $Z$ is infinite and $\mathcal S(A,B)$ is Lyapunov stable, Proposition~\ref{prop:7-infinite-critical} gives $A^2=B^2=0$. Conversely, under the standing assumption $\rho_{\mathbb T}(A,B)=1$, this nilpotent condition implies $|\operatorname{tr}(AB)|=1$ because
\[ \rho_{\mathbb T}(A,B)=\sqrt{|\operatorname{tr}(AB)|}. \]
Proposition~\ref{prop:7-infinite-critical} then proves neutral stability. This gives alternative~(a).

Suppose henceforth that $Z$ is finite. For a toral zero $(z_0,w_0)$, the numbers $z_0^{-1}$ and $w_0^{-1}$ are unimodular eigenvalues of $T(w_0)$ and $U(z_0)$, respectively. They are algebraically simple precisely when
\[ F_z(z_0,w_0)\ne0,\qquad F_w(z_0,w_0)\ne0. \]
If either derivative vanishes, Lemma~\ref{lem:7-peripheral-transfer} rules out Lyapunov stability. We may therefore assume that both derivatives are nonzero at every point of $Z$.

Fix $(z_0,w_0)\in Z$. The implicit function theorem, in logarithmic coordinates
\[ z=z_0e^u,\qquad w=w_0e^v, \]
gives an analytic function $u=f(v)$, with $f(0)=0$, satisfying
\begin{equation}\label{eq:alg-implicit}
F(z_0e^{f(v)},w_0e^v)=0.
\end{equation}
Differentiating at $v=0$ gives
\[ f'(0)=-\frac{w_0F_w(z_0,w_0)}{z_0F_z(z_0,w_0)}=s\ne0. \]
The eigenvalue branch of $T$ is
\[ \lambda(w_0e^v)=z_0^{-1}e^{-f(v)}. \]
Since $|\lambda(w_0e^{it})|\le1$ and equality holds at $t=0$, the function $\operatorname{Re}f(it)$ is nonnegative and has a local minimum at zero. Its first derivative at zero vanishes, so $s\in\mathbb R$. Moreover, for small $\delta>0$, the point $w_0e^{-\delta}$ lies inside the unit disk and
$\operatorname{Re}f(-\delta)\ge0$. Since $f(-\delta)=-s\delta+O(\delta^2)$ and $s\ne0$, it follows that
\begin{equation}\label{eq:alg-negative-slope}
s<0.
\end{equation}

Consider the exponential tangent curve
\[ z=z_0e^{sv},\qquad w=w_0e^v \]
and define
\[ G(v)=F(z_0e^{sv},w_0e^v). \]
By the definition of $s$, $G(0)=G'(0)=0$. Expanding $F$ gives
\begin{align*}
G(v)={}&1-\alpha z_0e^{sv}-\beta w_0e^v +pz_0^2e^{2sv}+qw_0^2e^{2v}\\ 
&+\gamma z_0w_0e^{(s+1)v}.
\end{align*}
Consequently,
\[ G^{(j)}(0)=R_j,\qquad j=2,3,4, \]
where $R_j$ is given by \eqref{eq:algebraic-Rj}.

Comparing $G(v)$ with \eqref{eq:alg-implicit}, and using $L=z_0F_z(z_0,w_0)\ne0$, yields
\begin{equation}\label{eq:alg-derivative-relations}
\begin{aligned}
f''(0)&=-\frac{R_2}{L},\\
f'''(0)&=-\frac{R_3}{L} &&\text{if }R_2=0,\\
f^{(4)}(0)&=-\frac{R_4}{L} &&\text{if }R_2=R_3=0.
\end{aligned}
\end{equation}
Indeed, writing $f(v)=sv+\delta(v)$ in \eqref{eq:alg-implicit} gives
\[ 0=G(v)+L\delta(v) +O\bigl(v\delta(v)\bigr)+O\bigl(\delta(v)^2\bigr), \]
from which the identities follow by comparing successive Taylor coefficients.

Since $s$ is real,
\[ \operatorname{Re}f(it) =\frac12\operatorname{Re}\left(\frac{R_2}{L}\right)t^2 +O(t^3).\]
Thus \eqref{eq:algebraic-quadratic} gives isolated quadratic contact of the transfer eigenvalue with the unit circle. The phase condition in Theorem~\ref{thm:2x2-classification} is vacuous in this case.

If $R_2=R_3=0$, then the first three derivatives of $f$ beyond its constant term vanish, and
\[\operatorname{Re}f(it) =-\frac1{24}\operatorname{Re} \left(\frac{R_4}{L}\right)t^4+O(t^5). \]
Hence \eqref{eq:algebraic-quartic} gives isolated quartic contact. The equalities $R_2=R_3=0$ ensure that the quadratic and cubic phase coefficients vanish, as required by Theorem~\ref{thm:2x2-classification}.

These local conditions also give the required phase and contact properties for the eigenvalue branches of $U$. Indeed, the corresponding zero curve in the opposite direction is described by the analytic inverse $v=f^{-1}(u)$. If $f$ has quadratic contact, its inverse does too, because $s<0$ and its quadratic real coefficient changes by the factor $-s^{-3}>0$. If $f(v)=sv+cv^4+O(v^5)$ with $\operatorname{Re}c>0$,
then
\[ f^{-1}(u)=s^{-1}u-cs^{-5}u^4+O(u^5), \]
and $-s^{-5}>0$. Thus the inverse branch has quartic contact and no quadratic or cubic phase terms. It follows that either \eqref{eq:algebraic-quadratic} or \eqref{eq:algebraic-quartic} at every toral zero suffices for Lyapunov stability, by Theorems~\ref{thm:finite-critical} and~\ref{WienerNormTheorem}.

For necessity, suppose that $S(A,B)$ is Lyapunov stable and $Z$ is finite. At each toral zero, let $2m$ be the contact order of the corresponding
eigenvalue branch of $T$. By Theorem~6.2, $m\in\{1,2\}$, and in the quartic case the quadratic and cubic phase coefficients vanish.

For $m=1$, quadratic contact gives $\operatorname{Re}(R_2/L)>0$, namely \eqref{eq:algebraic-quadratic}. For $m=2$, quartic contact and phase flatness imply $f''(0)=f'''(0)=0$, hence $R_2=R_3=0$, and the positive quartic contact coefficient gives $\operatorname{Re}(R_4/L)<0$. This is \eqref{eq:algebraic-quartic}. Therefore the stated algebraic conditions are also necessary. Finally, since $\rho_{\mathbb T}(A,B)=1$, Lyapunov stability
is necessarily neutral stability.
\end{proof}

\begin{rem}
The criterion requires no eigenvalue expansions. The toral zeros of $F$ may be found by solving the polynomial equation $F(z,w)=0$ together with
$|z|=|w|=1$. Once these points are known, only $R_2,R_3,R_4$ need be evaluated. In particular, a stable nonexceptional system cannot have an isolated critical eigenvalue with contact order six or higher.
\end{rem}

\begin{rem}
The classification also extends to higher-dimensional pairs that admit a simultaneous similarity reduction to blocks of size at most two. In particular, this includes pairs of normal matrices, each having at most two distinct eigenvalues.
	
Indeed, by the spectral theorem, such matrices can be written as
\[ A=\alpha_1 I+(\alpha_2-\alpha_1)P, \qquad B=\beta_1 I+(\beta_2-\beta_1)Q, \]
where $P$ and $Q$ are orthogonal projections. By the canonical decomposition for two orthogonal projections \cite{Halmos69}, the space $\mathbb C^n$ admits an orthogonal direct sum decomposition into common reducing subspaces of dimension at most two for $P$ and $Q$, and hence for $A$ and $B$.
	
The corresponding FM system therefore decouples into scalar and $2\times2$ systems. Its stability classification follows by applying the scalar criterion and Theorem~\ref{thm:2x2-classification} to the individual blocks.
\end{rem}

We conclude this section with examples illustrating the different stability mechanisms in the classification, including the exceptional nilpotent case, isolated quadratic and quartic contact, and the occurrence of multiple peripheral eigenvalues.

\begin{ex}[The exceptional nilpotent case]
Consider the matrices
\[ A=\begin{bmatrix}0&1\\0&0\end{bmatrix},
\qquad
B=\begin{bmatrix}0&0\\1&0\end{bmatrix}. \]
These matrices have no common eigenvector and satisfy
\[ A^2=B^2=0,\qquad\operatorname{tr}(AB)=1. \]
Here $F(z,w)=1-zw$, so the toral zero set is the entire curve $zw=1$ on $\mathbb T^2$. Alternative~(a) of Corollary~\ref{cor:algebraic-criterion}
shows that $\mathcal S(A,B)$ is neutrally stable.
\end{ex}

\begin{ex}[An isolated quadratic critical point]
Consider the matrices
\[ A=\begin{bmatrix}0&1\\0&0\end{bmatrix},
\qquad
B=\begin{bmatrix}\frac12&0\\[2pt]\frac12&0\end{bmatrix}. \]
The matrices have no common eigenvector and $\rho(A)=0$, $\rho(B)=\frac12$. We have
\[ F(z,w)=1-\frac w2-\frac{zw}{2}, \qquad \lambda(w)=\frac{w}{2-w}, \]
where $\lambda(w)$ is the nonzero eigenvalue of $T(w)$. For $|w|=1$, $|\lambda(w)|=|2-w|^{-1}\le1$, with equality only at $w=1$. Since $\rho(B)<1$,
the factorization $F(z,w)=\det(I-wB)(1-z\lambda(w))$ shows that $F$ has no zeros in the open bidisk. As $F(1,1)=0$, it follows that $\rho_{\mathbb T}(A,B)=1$. The unique toral zero is $(1,1)$, where
\[ L=-\frac12,\qquad s=-2,\qquad R_2=-1, \qquad \operatorname{Re}\frac{R_2}{L}=2>0. \]
Thus the quadratic-contact test holds and the system is neutrally stable.
\end{ex}

\begin{ex}[A stable quartic critical point]
Consider the matrices
\[ A=\begin{bmatrix}-\frac15&0\\[2pt]0&0\end{bmatrix},
\qquad
B=\begin{bmatrix}-\frac45&1\\[2pt]-2&2\end{bmatrix}. \]
These matrices have no common eigenvector. Moreover, $\rho(A)=\frac15$ and the eigenvalues of $B$ are $(3\pm i)/5$, so $\rho(B)<1$. We obtain
\[ F(z,w)=\frac{5-6w+2w^2+z(1-2w)}5, \qquad \lambda(w)=\frac{2w-1}{5-6w+2w^2}, \]
where $\lambda(w)$ is the nonzero eigenvalue of $T(w)$. For $|w|=1$,
\[ |5-6w+2w^2|^2-|2w-1|^2=10|1-w|^4. \]
The denominator has no zeros on the closed unit disk, so the maximum modulus principle gives $|\lambda(w)|\le1$ for $|w|\le1$. As in the preceding example, $F$ has no zeros in the open bidisk, while $F(1,1)=0$. Thus $\rho_{\mathbb T}(A,B)=1$, and $(1,1)$ is its only toral zero.

At this point,
\[ L=-\frac15,\qquad s=-4,\qquad R_2=R_3=0,\qquad R_4=24.\]
Consequently,
\[ \operatorname{Re}\left(\frac{R_4}{L}\right)=-120<0,\]
so the quartic-contact test holds and the system is neutrally stable. Equivalently, the critical transfer eigenvalue has expansion
\[ \log\lambda(e^{it})=4it-5t^4+O(t^5), \]
showing quartic contact with no quadratic or cubic phase term.
\end{ex}

\begin{ex}[An isolated quartic critical point: instability]
Consider the matrices
\[ A=\begin{bmatrix}\frac47&0\\[2pt]\frac12&0\end{bmatrix},
\qquad
B=\begin{bmatrix}0&1\\[2pt]-\frac1{14}&0\end{bmatrix}. \]
These matrices have no common eigenvector, and $\rho(A)=\frac47<1$, $\rho(B)=1/\sqrt{14}<1$. Their characteristic determinant and nonzero transfer eigenvalue are
\[ F(z,w)=1+\frac{w^2}{14} -z\left(\frac47+\frac w2\right), \qquad \lambda(w)=\frac{8+7w}{14+w^2}. \]
For $|w|=1$,
\[ |14+w^2|^2-|8+7w|^2=14|1-w|^4.\]
Since $\rho(B)<1$, the maximum modulus principle and the zero-free bidisk argument give $\rho_{\mathbb T}(A,B)=1$; equality occurs at $F(1,1)=0$. The unique toral zero is $(1,1)$. At this point,
\[ L=-\frac{15}{14},\qquad s=-\frac13, \qquad R_2=0,\qquad R_3=\frac49\ne0. \]
Thus the quadratic test fails, while the quartic test fails because $R_3\ne0$. Hence $\mathcal S(A,B)$ is unstable. Indeed,
\[ -\log|\lambda(e^{it})| =\frac7{225}t^4+O(t^6), \qquad \arg\lambda(e^{it}) =\frac13t+\frac{28}{405}t^3+O(t^5). \]
The failure comes from the nonzero cubic phase term, not from the order of contact.
\end{ex}

\begin{ex}[An isolated sixth-order critical point: instability] \label{ex:sixth-order-contact}
Consider the matrices
\[ A=\begin{bmatrix}
0&1\\[2pt]
\frac1{125}&-\frac{52}{125}
\end{bmatrix}, \qquad
B=\begin{bmatrix}
1&-1\\[2pt]
\frac7{25}&-\frac3{125}
\end{bmatrix}. \]
These matrices have no common eigenvector, since
\[ \det(AB-BA)=-\frac{93312}{390625}\ne0. \]
Their characteristic determinant is
\[ F(z,w)= \frac{125+52z-122w-z^2+32w^2-86zw}{125}. \]

Set
\[ D(w)=125-122w+32w^2, \qquad N(w)=86w-52. \]
The eigenvalues of the transfer matrix $T(w)=(I-wB)^{-1}A$ satisfy
\[ D(w)\lambda^2-N(w)\lambda-1=0. \]
Since
\[ \rho(B)=\sqrt{\frac{32}{125}}<1, \]
the polynomial $D$ has no zeros on the closed unit disk.

We first verify the spectral conditions. For $|w|=1$, put $d=|1-w|^2$. Direct calculation gives
\[ |D(w)|^2=1225+3154d+4000d^2>1\]
and
\[ \begin{aligned}
&\bigl(|D(w)|^2-1\bigr)^2-\bigl|N(w)\overline{D(w)} +\overline{N(w)}\bigr|^2\\
&\hspace{15mm}=16000d^3(459+1000d).
\end{aligned} \]
The right-hand side is strictly positive for $w\ne1$. By the quadratic Schur--Cohn criterion, both eigenvalues of $T(w)$ lie strictly inside the unit disk when $|w|=1$ and $w\ne1$.

At $w=1$, the transfer eigenvalues are
\[ \lambda(1)=1,\qquad \mu(1)=-\frac1{35}. \]
Thus $\rho(T(w))\le1$ on the unit circle, with equality only at $w=1$. The subharmonic maximum principle gives the same bound throughout the closed unit disk. Using
\[ F(z,w)=\det(I-wB)\det(I-zT(w)), \]
we conclude that $F$ has no zeros in the open bidisk. Hence
\[ \rho_{\mathbb T}(A,B)\le1. \]
On the other hand,
\[ A+B=
\begin{bmatrix}
1&0\\[2pt]
\frac{36}{125}&-\frac{11}{25}
\end{bmatrix}\]
has eigenvalues $1$ and $-11/25$. Therefore
\[ \rho_{\mathbb T}(A,B)=1, \]
so (SC1) holds.

Moreover, the only toral zero of $F$ is $(1,1)$. Consequently, a unimodular eigenvalue of $zA+wB$ can occur only when $z=w$, in which case
\[ zA+wB=z(A+B) \]
has a simple unimodular eigenvalue. Thus (SC2) also holds.

We now examine the critical eigenvalue branch. The branch satisfying $\lambda(1)=1$ is
\[ \lambda(w)= \frac{N(w)+\sqrt{N(w)^2+4D(w)}}{2D(w)},\]
where the analytic square root is chosen to equal $36$ at $w=1$.

Expanding in logarithmic coordinates gives
\[ \log\lambda(e^s) =4s+\frac53s^3-\frac{52}{27}s^5 +\frac{125}{54}s^6+O(s^7). \]
Consequently,
\[ -\log|\lambda(e^{it})| =\frac{125}{54}t^6+O(t^8), \]
while
\[ \arg\lambda(e^{it}) =4t-\frac53t^3+O(t^5). \]

Thus the critical eigenvalue has isolated contact of order six ($m=3$), but its first nonlinear phase coefficient is
\[ b_3=-\frac53\ne0. \]
The phase-flatness condition of Theorem~\ref{thm:finite-critical} therefore fails. In fact, that theorem gives
\[ \|T^r\|_{\mathcal W} \ge c\,r^{1/3-1/6} =c\,r^{1/6}.\]
By Theorem~\ref{WienerNormTheorem}, the system $\mathcal S(A,B)$ is unstable.

This example shows that (SC1) and (SC2) permit isolated critical eigenvalues with contact order greater than four, although Theorem~\ref{thm:2x2-classification} excludes such contact orders for Lyapunov-stable $2\times2$ systems.
\end{ex}

\begin{ex}[Two peripheral eigenvalues at a critical point]
Let
\[ A=\begin{bmatrix}\frac35&0\\[2pt]0&-\frac35\end{bmatrix},
\qquad
B=\begin{bmatrix}0&\frac45\\[2pt]\frac45&0\end{bmatrix}.\]
Both matrices have full rank and no common eigenvector. Here
\[ F(z,w)=1-\frac9{25}z^2-\frac{16}{25}w^2, \qquad \lambda_\pm(w)=\pm\frac3{\sqrt{25-16w^2}}. \]
For $|w|=1$, both eigenvalues of $T(w)$ have modulus at most one, with equality precisely at $w=\pm1$; since $\rho(B)=4/5<1$, it follows as above that $\rho_{\mathbb T}(A,B)=1$. The toral zero set is
\[ Z=\{(\pm1,\pm1)\}.\]
At all four points, both partial derivatives of $F$ are nonzero, and
\[ L=-\frac{18}{25},\qquad s=-\frac{16}{9}, \qquad \operatorname{Re}\frac{R_2}{L}=\frac{800}{81}>0. \]
Thus the quadratic-contact test holds at every toral zero, and $\mathcal S(A,B)$ is neutrally stable. Although there are two peripheral eigenvalues
at each critical value $w=\pm1$, each eigenvalue branch has quadratic contact. The test is applied separately at each corresponding toral zero.
\end{ex}

\section{Conclusion}

We have established a Wiener-algebra characterization of Lyapunov stability for Fornasini--Marchesini systems with arbitrary bounded boundary data and used it to obtain a complete stability classification for $2\times 2$ coefficient matrices. The results reveal several distinct mechanisms governing stability on the critical spectral boundary. Neutral stability occurs when critical modes persist but their contributions remain uniformly controlled. For isolated critical eigenvalues, this depends on a delicate balance between the order of contact with the unit circle and the variation of the eigenvalue phase. When the phase is sufficiently close to affine relative to the contact order, the associated Wiener norms remain bounded. By contrast, nonlinear phase terms of order lower than the contact order cause these norms to grow, even though the eigenvalues remain in the closed unit disk. In simultaneously triangularizable systems, a different source of instability is the resonant coupling of critical modes, which can produce unbounded solutions. These phenomena illustrate why spectral information alone does not determine Lyapunov stability.

The classification also identifies an exceptional mechanism for neutral stability. When $A^2=B^2=0$ and $|\operatorname{tr}(AB)|=1$, critical eigenvalues persist along entire arcs of the unit circle, yet the corresponding transfer matrix powers have uniformly bounded Wiener norms.
This case contrasts with the generic situation of isolated critical points and illustrates the rigidity required for neutral stability when the critical set is infinite.

An important feature of the $2\times 2$ classification is the role of algebraic simplicity of peripheral eigenvalues. For matrices with no common eigenvector, a repeated semisimple eigenvalue of either transfer matrix would force that matrix to be a scalar multiple of the identity, implying that $A$ and $B$ commute. Consequently, every repeated peripheral eigenvalue in the nontriangularizable case is defective and leads to instability. Thus, for Lyapunov-stable systems in this class, all peripheral transfer eigenvalues are algebraically simple. This allows the stability problem to be reduced to estimates for local analytic eigenvalue branches and their spectral projections.

Extending the classification to general $n\times n$ matrices presents additional challenges. In higher dimensions, repeated semisimple peripheral eigenvalues can occur even when $A$ and $B$ have no common eigenvector. Such eigenvalues may undergo splitting or collisions, and individual eigenvalue branches need not be analytic. Moreover, the geometry of the critical set and the interactions among peripheral spectral subspaces may be substantially more complicated. Nevertheless, the Wiener-algebra characterization in Theorem~\ref{WienerNormTheorem} remains valid in arbitrary dimensions. A natural direction for further research is therefore to extend the local Wiener-algebra estimates to matrix-valued spectral clusters, with the goal of developing stability criteria that can accommodate repeated semisimple eigenvalues and eigenvalue collisions.

\section*{Acknowledgments}

The authors used ChatGPT (OpenAI) to assist with manuscript editing, mathematical exposition, and preliminary verification of proofs and calculations. The authors independently verified the mathematical results. The authors assume responsibility for all content.


\begin{thebibliography}{99}

\bibitem{BaCl23}
O. Bachelier, T. Cluzeau, A. Rigaud,
F. J. Silva \`Alvarez, and N. Yeganefar,
\newblock A necessary and sufficient condition of
asymptotic stability for a class of
Fornasini--Marchesini models,
\newblock \emph{Linear Algebra Appl.},
658 (2023), pp. 206--232.

\bibitem{BeHe53}
A. Beurling and H. Helson,
\newblock Fourier-Stieltjes transforms with
bounded powers,
\newblock \emph{Math. Scand.},
1 (1953), pp. 120--126.

\bibitem{BoMc26S}
A. Bourget and T. McMillen,
\newblock Stability of doubly-indexed discrete
linear systems,
\newblock \emph{SIAM J. Matrix Anal. Appl.},
to appear; arXiv:2610.36173 (2026).

\bibitem{Br68}
P. Brenner,
\newblock Power bounded matrices of
Fourier-Stieltjes transforms,
\newblock \emph{Math. Scand.},
22 (1968), pp. 115--129.

\bibitem{Chesi2024}
G. Chesi,
\newblock Analyzing stability in 2D systems via
LMIs: From pioneering to recent contributions,
\newblock \emph{Annu. Rev. Control},
57 (2024), article 100933,
\url{https://doi.org/10.1016/j.arcontrol.2024.100933}.

\bibitem{FM78}
E. Fornasini and G. Marchesini,
\newblock Doubly-indexed dynamical systems:
State-space models and structural properties,
\newblock \emph{Math. Systems Theory},
12 (1978), pp. 59--72.

\bibitem{FM80}
E. Fornasini and G. Marchesini,
\newblock Stability analysis of 2-D systems,
\newblock \emph{IEEE Trans. Circuits Syst.},
27 (1980), pp. 1210--1217.

\bibitem{Halmos69}
P. R. Halmos,
\newblock Two subspaces,
\newblock Trans. Amer. Math. Soc.,
144 (1969), pp. 381--389.

\bibitem{GaRo18}
K. Ga{\l}kowski and E. Rogers,
\newblock Control systems analysis for the
Fornasini--Marchesini 2D systems model---progress
after four decades,
\newblock \emph{Internat. J. Control},
91 (2018), pp. 2801--2822.

\bibitem{Ka95}
T. Kato,
\newblock \emph{Perturbation Theory for
Linear Operators},
Springer, Berlin, 1995.

\bibitem{Ka04}
Y. Katznelson,
\newblock \emph{An Introduction to Harmonic Analysis},
3rd ed., Cambridge University Press,
Cambridge, 2004.

\bibitem{Le10}
V. V. Lebedev,
\newblock Quantitative estimates in Beurling--Helson type theorems,
\newblock \emph{Sb. Math.}, 201 (2010), pp. 1811--1836.

\bibitem{St93}
E. M. Stein,
\newblock \emph{Harmonic Analysis: Real-Variable Methods, Orthogonality, and Oscillatory Integrals},
Princeton University Press, Princeton, NJ, 1993.

\bibitem{Ve68}
E. Vesentini,
\newblock On the subharmonicity of the spectral radius,
\newblock \emph{Boll. Un. Mat. Ital.} (4), 1 (1968), pp. 427--429.

\end{thebibliography}
\end{document}